\documentclass[reqno,12pt]{amsart}

\usepackage{amsfonts,amsthm,amsmath,amssymb,amscd,mathrsfs,graphicx,xcolor,subfig,tikz}

\usepackage{hyperref}
\usepackage[capitalize]{cleveref}
\usepackage{graphics}
\usepackage{indentfirst}
\usepackage{cite}
\usepackage{bm, enumerate,xcolor}
\usepackage[dvips]{epsfig}
\usepackage{latexsym}
\usepackage{float}
\numberwithin{equation}{section}
\numberwithin{figure}{section}

\newcommand{\R}{\mathbb R}
\newcommand{\Sph}{\mathbb S^{n-1}}
\newcommand{\op}{(-\Delta)^\sigma}
\newcommand{\tail}[1]{\mathcal L_{#1}}
\newcommand{\ind}{\mathbf 1}
\newcommand{\dd}{\,d}
\newcommand{\avg}[1]{\langle #1\rangle}
\newcommand{\arxiv}[1]{\href{https://arxiv.org/abs/#1}{arXiv:#1}}

\newtheorem{theorem}{Theorem}[section]
\newtheorem{remark}{Remark}[section]
\newtheorem{definition}{Definition}[section]
\newtheorem{lemma}{Lemma}[section]
\newtheorem{corollary}[theorem]{Corollary}
\newtheorem{proposition}[theorem]{Proposition}

\def\be{\begin{eqnarray}}
	\def\ee{\end{eqnarray}}
\def\ba{\begin{aligned}}
	\def\ea{\end{aligned}}
\def\bay{\begin{array}}
	\def\eay{\end{array}}
\def\bca{\begin{cases}}
	\def\eca{\end{cases}}

\def\bt{\begin{theorem}}
	\def\et{\end{theorem}}
\def\bc{\begin{corollary}}
	\def\ec{\end{corollary}}
\def\bl{\begin{lemma}}
	\def\el{\end{lemma}}
\def\bp{\begin{proposition}}
	\def\ep{\end{proposition}}
\def\br{\begin{remark}}
	\def\er{\end{remark}}
\def\bd{\begin{definition}}
	\def\ed{\end{definition}}
\def\bpf{\begin{proof}}
	\def\epf{\end{proof}}
\def\bex{\begin{example}}
	\def\eex{\end{example}}
\def\bq{\begin{question}}
	\def\eq{\end{question}}
\def\bas{\begin{assumption}}
	\def\eas{\end{assumption}}
\def\ber{\begin{exercise}}
	\def\eer{\end{exercise}}

\def\XXint#1#2#3{{\setbox0=\hbox{$#1{#2#3}{\int}$ }
		\vcenter{\hbox{$#2#3$ }}\kern-.6\wd0}}

\begin{document}

\title[Classification of isolated singularities]{Classification of isolated singularities for the Serrin-critical fractional Laplacian equation}

\author{Yingshu L\"{u}\textsuperscript{1}, Meiqing Xu\textsuperscript{2}}
\thanks{\textsuperscript{1} Mathematics and Science College, Shanghai Normal University, Shanghai, 200234, China. Email: yingshulv@shnu.edu.cn.}
\thanks{\textsuperscript{2} Corresponding author. School of Mathematical Sciences, Fudan University, Shanghai 200433, China. Email: meiqing\_xu@fudan.edu.cn.}

\date{}

\begin{abstract}
We classify isolated singularities of positive solutions to the
Serrin-critical equation
\[
 (-\Delta)^\sigma u=u^{\frac{n}{n-2\sigma}}
 \quad\text{in }B_1\setminus\{0\},\qquad 0<\sigma<\frac n2.
\]
A unified argument applies to all orders in this range, without
assuming the super polyharmonic property.
Let $r=|x|$ and $t=\log(1/r)$. We prove that either the singularity
is removable or
\[
 r^{n-2\sigma}t^{\frac{n-2\sigma}{2\sigma}}u(x)
 =A\left(1-q\frac{\log t}{t}+\frac{b_u}{t}
          +O\left(\frac{(\log t)^2}{t^2}\right)\right)
 \quad\text{as }r\to0,
\]
where $A>0$ and $q$ depend only on $n$ and $\sigma$, while the
coefficient $b_u$ of the second correction term depends on the solution.
This extends the asymptotic expansion of
Ma and Zang~(arXiv:2611.03483) from the ordinary Laplacian
to all orders in this range. We further determine the optimal rate of asymptotic
radial symmetry and obtain a sharp estimate for the difference between any two singular solutions after a suitable rescaling.
\end{abstract}

\maketitle


\section{Introduction}
The fractional Laplacian
\[
  \widehat{(-\Delta)^\sigma u}(\xi)
  := |\xi|^{2\sigma}\widehat{u}(\xi),
  \qquad \sigma>0,
\]
is a natural generalization of $-\Delta$. For $0<\sigma<1$,
it describes long-range interactions in models of anomalous diffusion,
phase transitions, and crystal dislocations~\cite{BV,SV,Valdinoci}.
In this paper, we study the asymptotic behavior near the origin of positive
solutions to
\begin{equation}\label{model}
   (-\Delta)^\sigma u=u^p\quad\text{in }B_1\setminus\{0\},
   \qquad p=\frac{n}{n-2\sigma},
\end{equation}
where $B_1\subset\R^n$ is the unit ball centered at the origin, $n\geq1$
and $\sigma\in(0,n/2)$ is a real number. For $(-\Delta)^\sigma u=u^s$ with $s>1$, the Serrin exponent and Sobolev exponent are
\[
 p_{\rm Ser}=\frac{n}{n-2\sigma}\qquad\text{and}\qquad
 p_{\rm Sob}=\frac{n+2\sigma}{n-2\sigma},
\]
respectively.

When $\sigma=1$ and $n\geq3$, the isolated singularities of positive
solutions to $-\Delta u=u^s$ have been extensively studied. For
$1<s<n/(n-2)$, Lions \cite{Lions} proved that a solution with a
nonremovable singularity satisfies $u(x)\sim c_0|x|^{2-n}$ as $x\to0$ for some $c_0>0$ depending
on the solution. In the range $n/(n-2)<s<(n+2)/(n-2)$, Gidas and Spruck
\cite{GS} established the precise power asymptotics $u(x)\sim C_{n,s}|x|^{-2/(s-1)}$, with $C_{n,s}>0$ depends only on $n$ and $s$.
At the Serrin exponent, Aviles \cite{Av1,Av2} proved that every
solution with a nonremovable singularity satisfies
\begin{equation}\label{AvilesLimit}
 \lim_{x\to0}|x|^{n-2}
 \left(\log\frac1{|x|}\right)^{\frac{n-2}{2}}u(x)
 =\left(\frac{(n-2)^2}{2}\right)^{\frac{n-2}{2}}.
\end{equation}
In what follows we write $r=|x|$, $t=\log(1/r)$ and
$A_n=\bigl((n-2)^2/2\bigr)^{(n-2)/2}$.

For every sufficiently small $\varepsilon>0$, Chan and DelaTorre \cite[Theorem~1.1]{CD0} constructed a positive radial singular solution $u_\varepsilon$ in $B_1\setminus\{0\}$ satisfying
\[
 r^{n-2}t^{\frac{n-2}{2}}u_\varepsilon(r)
 =A_n\left(1-\frac{n}{4}\frac{\log t}{t}
 +\frac{(n-2)\log\varepsilon}{2t}
 +O_\varepsilon(t^{-3/2})\right)
 \quad\text{as }r\to0.
\]
For the equation $-\Delta u=-u^{n/(n-2)}$ in an exterior domain, V\'eron
\cite[Lemme~3.3]{Veron} obtained a logarithmic correction of order
$(\log\log r)/\log r$ in the asymptotic expansion of positive
radial solutions as $r\to\infty$. Xu and Yang \cite{XY} extended Aviles' result to weak solutions
of the Serrin-critical $p$-Laplace equation.
For further results, see~\cite{GV,KV,MZineq,MZp,XYLane,YangP}
on isolated singularities of solutions to $p$-Laplace equations.

For $0<\sigma<1$, Wei and Wu \cite{WW} (see also Chen and Hajaiej
\cite[Theorem~1.1]{CH}) proved that solutions of \eqref{model} with
a nonremovable singularity satisfy the two-sided logarithmic estimate
\[
c_1\le |x|^{n-2\sigma}\left(\log\frac1{|x|}\right)^{\frac{n-2\sigma}{2\sigma}}u(x)\le c_2
\]
near the origin for some $c_1,c_2>0$.
Writing  $\theta=x/r$.
Chan and DelaTorre \cite[Theorem~4.1]{CD} reduced the integral equation to an asymptotic first order ODE and 
further proved that
\begin{equation}\label{CDexp}
 r^{n-2\sigma}t^{\frac{n-2\sigma}{2\sigma}}u(r\theta)
 =A\left(1-q\frac{\log t}{t}
          +O\left(\frac1t\right)\right) \quad\text{as }r\to0,
\end{equation}
where $A$ and $q$ are given by \eqref{coeff} below.
In this range, $A>0$ and $q>0$.
Their result assumes that $u\in C^2(B_1\setminus\{0\})$ is a positive
solution of \eqref{model} satisfying
\[
 \int_{\R^n\setminus B_1}
 \frac{|u(y)|}{(|y|^2-1)^\sigma |y|^n}\,dy<\infty.
\]

For higher-order equations, an important issue is the super polyharmonic
property, i.e., the signs of the intermediate derivatives.
For $\sigma=2$, Andrade and do \'O \cite[Theorem~2]{AO}
established the analogue of Aviles' result  \eqref{AvilesLimit} under the
assumption $-\Delta u>0$.
For $\sigma=3$, Andrade and Wei \cite[Theorem~1]{AW}
obtained an analogous result under the assumptions
$-\Delta u\geq0$ and $\Delta^2u\geq0$.
Recently, Ma and Zang \cite{MZ} studied Lane--Emden systems on the
Serrin critical curves.
\cite[Theorem~1.3]{MZ} yields precisely the expansion \eqref{expansion} below.
For $\sigma=2$, under the assumption $-\Delta u>0$, Ma and Zang \cite[Theorem~1.4]{MZ}
proved that every solution with a nonremovable singularity satisfies
\[
 \lim_{x\to0}|x|^{n-4}
 \left(\log\frac1{|x|}\right)^{\frac{n-4}{4}}u(x)
 =\left(\frac{(n-2)(n-4)^2}{2}\right)^{\frac{n-4}{4}}.
\]
For related results on isolated singularities, see~\cite{JX,YangBih}.
For the super polyharmonic property in the whole space,
see~\cite{AGHW,CDQ,Xu}.

It is natural to ask whether one can classify isolated
singularities of solutions to \eqref{model} for all
$\sigma\in(0,n/2)$ without assuming the super polyharmonic
property. In the nonremovable case, a finer question arises
as to how the asymptotic behavior depends on the particular
solution. Since the first two terms in \eqref{CDexp} depend
only on $n$ and $\sigma$, we refine the
expansion further by determining the coefficient of $1/t$.

For $\gamma>0$, set
\begin{equation}\label{tails}
 \tail{\gamma}=\left\{v\in L^1_{\rm loc}(\R^n)\ \bigg|\
 \int_{\R^n}\frac{|v(x)|}{1+|x|^{n+2\gamma}}\dd x<\infty\right\}.
\end{equation}
Throughout the paper, a solution of \eqref{model} is a positive function
$u\in C(B_1\setminus\{0\})$ satisfying
\begin{equation}\label{weak}
 \int_{\Omega_\sigma}u(-\Delta)^\sigma\phi\dd x
 =\int_{B_1\setminus\{0\}} u^p\phi\dd x
 \quad\text{for every }\phi\in C_c^\infty(B_1\setminus\{0\}).
\end{equation}
If $\sigma$ is an integer, we take $\Omega_\sigma=B_1\setminus\{0\}$. In
this case no integrability at the origin is assumed. If $\sigma$ is
noninteger, we take $\Omega_\sigma=\R^n$ and require $u\in\tail{\sigma}$.
The exterior values of $u$ may change sign. The singularity is called
removable if $u$ extends continuously across the origin and satisfies
the equation in $\mathcal D'(B_1)$.

Let $\omega=|\Sph|$ and denote the Riesz kernel of order $\beta$ by
$\Phi_\beta(x)=\kappa_\beta|x|^{\beta-n}$, where
\[
 \kappa_\beta=\frac{\Gamma((n-\beta)/2)}
 {2^\beta\pi^{n/2}\Gamma(\beta/2)},\qquad 0<\beta<n.
\]
We set
\begin{equation}\label{coeff}
 A=\left(\frac{n-2\sigma}{2\sigma\omega\kappa_{2\sigma}}\right)^{\frac{n-2\sigma}{2\sigma}},\quad
 q=\frac{n(n-2\sigma)}{8\sigma^2}
 \bigl[\psi(1)+\psi(n/2)-\psi(n/2-\sigma)-\psi(\sigma)\bigr],
\end{equation}
where $\psi=\Gamma'/\Gamma$. Let $r=|x|$, $\theta=x/|x|$ and $t=\log(1/r)$. Our first result is the following.

\begin{theorem}[Classification of singularities in the Serrin-critical case]\label{main}
Let $0<\sigma<n/2$ and let $u$ be a solution of \eqref{model}.
Then $u^p\in L^1_{\rm loc}(B_1)$, and the equation $$(-\Delta)^\sigma u=u^p$$ holds in
$\mathcal D'(B_1)$. Moreover, exactly one of the following alternatives holds.
\begin{enumerate}
 \item The singularity at the origin is removable.
 \item The singularity at the origin is nonremovable and there exists a
 unique constant $b_u\in\R$ such that, as $r\to0$,
 \begin{equation}\label{expansion}
  r^{n-2\sigma}t^{\frac{n-2\sigma}{2\sigma}}u(r\theta)
  =A\left(1-q\frac{\log t}{t}+\frac{b_u}{t}
           +O\left(\frac{(\log t)^2}{t^2}\right)\right)
 \end{equation}
 uniformly in $\theta\in\Sph$.
\end{enumerate}
\end{theorem}

Theorem~\ref{main} extends the asymptotic expansion obtained by
Ma and Zang~\cite[Theorem~1.3]{MZ} for $\sigma=1$ to the full
range $0<\sigma<n/2$. For $0<\sigma<1$, we show that the $O(1/t)$
remainder in the expansion \eqref{CDexp} of Chan and DelaTorre~\cite{CD}
has the form $b_u/t+O((\log t)^2/t^2)$, where $b_u$ depends on
the solution. For $\sigma=2$ and $3$, the authors of~\cite{AO,AW,MZ}
assumed the super polyharmonic property to obtain the main term
in \eqref{expansion}. We remove this assumption and determine both
correction terms.

To derive the two correction terms, Ma and Zang~\cite[Lemmas~7.2
and~7.3]{MZ} first estimate the rate at which each component approaches
its spherical mean. This allows them to control the errors in the
equations for the spherical means. Here we obtain the expansion
first. The key estimate is Lemma~\ref{refinedlemma}, in which the Riesz representation is used to express $r^{n-2\sigma}u(r\theta)$ in
terms of $\int_{B_r}u^p\dd y$ with an error uniform in $\theta$.
Integrating the resulting differential equation gives
\eqref{expansion}. We then use this expansion to determine the
optimal rate of convergence to the spherical mean in
Theorem~\ref{fine}(i).

We complement this classification with a direct construction, independent of Theorem \ref{main}, which shows that \eqref{expansion} is attained.
\begin{theorem}[Existence of singular solutions]\label{thm:existence}
For every $0<\sigma<n/2$, equation \eqref{model} admits both radial
and nonradial positive solutions with a nonremovable singularity
at the origin.
\end{theorem}

For every solution in Theorem~\ref{main}(ii), the super polyharmonic
property holds near the origin.

\begin{corollary}\label{sign}
Let \(u\) be a solution of \eqref{model} with a nonremovable singularity
at the origin. Then there exists $\rho\in(0,1)$
such that
\[
 (-\Delta)^k u>0 \quad\text{in }B_\rho\setminus\{0\}
 \quad\text{for every integer }k=1,\cdots,[\sigma].
\]
For each fixed noninteger $k\in(0,\sigma)$, the same conclusion
holds, with $\rho$ possibly depending on $k$, provided that $u$
is defined on $\R^n$ and $u\in\tail{k}$.
\end{corollary}

We next consider the asymptotic radial symmetry of singular solutions.
At the Sobolev exponent, this problem for the Yamabe equation was
studied by Caffarelli, Gidas and Spruck \cite{CGS}. Korevaar, Mazzeo, Pacard and Schoen \cite{KMPS}
obtained a refined approximation by deformations of radial solutions.
Further expansions were established by Han, Li and Li \cite{HLL}.
For the fourth order constant $Q$-curvature equation, see Ratzkin
\cite{Rat}.

At the Serrin exponent, let
\[
 \bar u(r)=\frac{1}{\omega}\int_{\Sph}u(r\theta)\dd\theta.
\]
It follows from \eqref{expansion} that
\[
 \frac{u(r\theta)}{\bar u(r)}
 =1+O\left(\frac{(\log t)^2}{t^2}\right)
 \longrightarrow 1 \quad\text{as }r\to0
\]
uniformly in $\theta$. However, for the absolute difference,
\eqref{expansion} gives only the upper bound
\[
 |u(r\theta)-\bar u(r)|
 \le C r^{2\sigma-n}t^{-\frac{n+2\sigma}{2\sigma}}(\log t)^2.
\]
Since the right-hand side tends to infinity as $r\to0$, a sharper
estimate is needed even to show that $u(r\theta)-\bar u(r)$ tends
to zero.
For $\sigma=1$, Ma and Zang~\cite[Lemma~7.2]{MZ} proved that
\begin{equation}\label{MZangular}
 |u(r\theta)-\bar u(r)|\le C_\delta r^\delta
 \qquad\text{for every }0<\delta<1,
\end{equation}
uniformly in $\theta$ for sufficiently small $r$.
Our aim is to determine the optimal decay rate of this difference for all $0<\sigma<n/2$.

Another natural question concerns how two singular solutions
of \eqref{model} differ near the origin.
By \eqref{expansion}, the first two terms in the asymptotic
expansions of $u$ and $v$ are the same, while the coefficients
$b_u$ and $b_v$ of $1/t$ may differ. This difference can be
eliminated by a suitable scaling. Indeed, for any $\lambda>0$,
the function
\[
 v_\lambda(x)=\lambda^{n-2\sigma}v(\lambda x)
\]
solves the same equation near the origin.
Replacing $t$ by
$t-\log\lambda$ in \eqref{expansion}, we have
\begin{equation}\label{scaling}
 b_{v_\lambda}=b_v+\frac{n-2\sigma}{2\sigma}\log\lambda.
\end{equation}
Thus there exists a unique $\lambda>0$ such that
\(
 b_{v_\lambda}=b_u.
\)
With this choice of $\lambda$, the first three terms in
the asymptotic expansions of $u$ and $v_\lambda$ coincide.
Our next result determines the precise asymptotic behavior
of $u-v_\lambda$ near the origin.

\begin{theorem}\label{fine}
Let $u$ be a solution of \eqref{model} with a nonremovable singularity
at the origin. Then the following assertions hold.
\begin{enumerate}
 \item There exists $\xi_u\in\R^n$ such that
 \begin{equation}\label{angular}
  u(r\theta)-\bar u(r)
  =rt^{\frac{n-2\sigma}{2\sigma}}\left(\xi_u\cdot\theta+O\left(\frac{\log t}{t}\right)\right).
 \end{equation}
 \item For any other solution $v$ of \eqref{model} with a nonremovable
 singularity, there exists a unique $\lambda>0$ such that, for some
 $L=L(u,v)\in\R$,
 \begin{equation}\label{matched}
  u(r\theta)-\lambda^{n-2\sigma} v(\lambda r\theta)
        =Lt^{\frac{n}{2\sigma}}+O\left(t^{\frac{n-2\sigma}{2\sigma}}\log t\right).
 \end{equation}
 Moreover, $\lambda=\exp\left(\frac{2\sigma}{n-2\sigma}(b_u-b_v)\right)$.
\end{enumerate}
Both estimates hold uniformly with respect to $\theta\in\Sph$ as $r\to0$.
\end{theorem}

For $\sigma=1$, Theorem~\ref{fine}(i) sharpens the estimate
\eqref{MZangular} of Ma and Zang~\cite[Lemma~7.2]{MZ} by identifying
the logarithmic factor needed at $\delta=1$. For every
$0<\sigma<n/2$, \eqref{angular} gives the optimal decay rate and shows that, after normalization, the difference between \(u\) and its spherical mean converges uniformly to a linear function of \(\theta\).
The nonradial example in the proof of Theorem~\ref{thm:existence}
has $\xi_u\ne0$, so the logarithmic factor cannot in general
be omitted.

Theorem~\ref{fine}(ii) compares two arbitrary singular solutions
of the scalar equation. The case $\sigma=1$ illustrates how this
differs from comparing the two components of a symmetric system.
In Ma and Zang~\cite[Theorem~1.3]{MZ}, the two components share
the same coefficient of $1/t$ and their difference is $O(t^{-n/2})$.
For two solutions of \eqref{model}, these coefficients may differ.
Even after the unique dilation that makes them agree, the
difference can grow like $t^{n/2}$. For every $0<\sigma<n/2$,
the radial solutions $U,V$ constructed in the proof of
Theorem~\ref{thm:existence} satisfy $b_U=b_V$ and $L(V,U)\ne0$,
showing that \eqref{matched} is sharp even for radial solutions.

To estimate the difference from the spherical mean, Ma and
Zang~\cite[Appendix~A]{MZ} construct a solution with the desired
decay and identify it by uniqueness among bounded solutions.
We adapt this argument to the integral equations for both
differences. In part~(ii), the dilation is essential. Unless
the coefficients of $1/t$ agree, the rescaled difference decays
too slowly to belong to the weighted space in which we prove
uniqueness by contraction (Lemma~\ref{exponentialdecay}).

The paper is organized as follows. In Section~\ref{sec:prelim}, we
establish the distributional extension and the local integral
representation. In Section~\ref{sec:asymptotics}, we prove Theorem~\ref{main}(i)
for solutions bounded near the origin and determine the exact
blow-up rate for all other solutions. In Section~\ref{sec:correction}, we complete the proof of
Theorem~\ref{main} and prove Corollary~\ref{sign}.
Section~\ref{sec:fine} is devoted to the proof of Theorem~\ref{fine}.
Finally, in Section~\ref{sec:construction}, we prove
Theorem~\ref{thm:existence}. The examples constructed there show
that both estimates in Theorem~\ref{fine} are sharp. Throughout the paper, $C$ denotes a positive
constant which may vary from line to line.

\section{Preliminaries}\label{sec:prelim}

Let \(0<\sigma<n/2\), and let \(u\) be a solution of \eqref{model}.
We first prove that \(u^p\in L^1_{\mathrm{loc}}(B_1)\) and that
\[
(-\Delta)^\sigma u=u^p\quad\text{in }\mathcal D'(B_1).
\]
For later use, we define
\begin{equation}\label{criticalrelations}
 p'=\frac{p}{p-1},\quad a=\frac{n-2\sigma}{2\sigma}.
\end{equation}

\begin{lemma}\label{test}
Let $\eta\in C_c^\infty(B_2)$ and $\eta_\rho(x)=\eta(x/\rho)$.
Then for any $\rho>0$,
\begin{equation}\label{cutoffbound}
 |\op\eta_\rho(x)|\le C\rho^{-2\sigma}
 \left(1+\frac{|x|}{\rho}\right)^{-n-2\sigma},
 \qquad x\in\R^n.
\end{equation}
The constant $C$ can be chosen uniformly for $\eta$ in a bounded subset
of $C_c^\infty(B_2)$.
\end{lemma}

\begin{proof}
By scaling, it suffices to prove \eqref{cutoffbound} for $\rho=1$.
With the convention $\widehat\eta(\xi)=\int_{\R^n}e^{-ix\cdot\xi}\eta(x)\dd x$,
we have
\[
 \|\op\eta\|_{L^\infty(\R^n)}
 \le (2\pi)^{-n}\int_{\R^n}|\xi|^{2\sigma}|\widehat\eta(\xi)|\dd\xi\le C.
\]
If $\sigma$ is an integer, $\op\eta$ vanishes outside $B_2$.
Otherwise, write $\sigma=m+s$ with $m\ge0$ an integer and $0<s<1$.
For $|x|\ge4$, the integral representation of $(-\Delta)^s$ gives
\[
 \op\eta(x)=-c_{n,s}(-\Delta_x)^m\int_{B_2}
             \frac{\eta(y)}{|x-y|^{n+2s}}\dd y.
\]
See also \cite{AJS}. Since $|x-y|\ge |x|/2$ for $y\in B_2$, differentiating
under the integral yields $$|\op\eta(x)|\le C|x|^{-n-2s-2m}.$$
This proves the lemma.
\end{proof}

\begin{lemma}\label{extension}
Under the assumptions of Theorem~\ref{main}, let \(u\) be a solution of \eqref{model}.  Then
\[
 u^p\in L^1_{\rm loc}(B_1)
 \quad\text{and}\quad
 \op u=u^p\quad\text{in }\mathcal D'(B_1).
\]
\end{lemma}

\begin{proof}
Choose $\eta\in C_c^\infty(B_1)$ with $0\le\eta\le1$ and
$\eta=1$ on $B_{1/2}$. For $0<r<1/4$, set $\eta_r(x)=\eta(x/r)$,
$\zeta_r=\eta-\eta_r$ and $$F(r)=\int_{B_{1/2}\setminus B_r}u^p\dd x.$$
Then $\zeta_r$ is a nonnegative test function equal to one on
$B_{1/2}\setminus B_r$.

If $\sigma$ is an integer, the product rule implies that each term of
$\op(\zeta_r^n)$ contains at least
$n-2\sigma$ undifferentiated factors. Hence
\[
 |\op(\zeta_r^n)|\le C\zeta_r^{n/p}
 \big(\ind_{B_1}+r^{-2\sigma}\ind_{B_r}\big).
\]
Testing with $\zeta_r^n$ and using H\"older's inequality, we obtain
\[
 F(r)\le X_r:=\int_{B_1}u^p\zeta_r^n\dd x
 =\int_{B_1\setminus\{0\}}u\op(\zeta_r^n)\dd x
 \le C X_r^{1/p}.
\]
Thus $F(r)$ is uniformly bounded.

If $\sigma$ is not an integer, we adapt the argument of Ao, Gonz\'alez,
Hyder and Wei \cite[Section~2.1]{AGHW}. Set
$M(r)=r^{-2\sigma}\int_{B_r}u\dd x$, which is finite by \eqref{tails}.
Testing with $\zeta_r$ gives
\[
 F(r)\le\int_{\R^n}u\op\zeta_r\dd x
 \le C+C M(r)+C F(r)^{1/p}.
\]
Indeed, the fixed cutoff contributes a bounded term. By Lemma~\ref{test}, one has
$$|\op\eta_r|\le Cr^{-2\sigma} \text{ in } B_r,  \ \|\op\eta_r\|_{L^{p'}(\R^n)}\le C,$$ so H\"older's inequality applies
on $B_{1/2}\setminus B_r$. Outside $B_{1/2}$, we use
$|\op\eta_r(x)|\le Cr^n|x|^{-n-2\sigma}$ and \eqref{tails}.
It follows that $$F(r)\le C(1+M(r)).$$

Put $r_j=2^{-j}r$. Since $M(r_{j+1})\le 2^{2\sigma(j+1)}M(r)$, then H\"older's inequality on $B_{r_j}\setminus B_{r_{j+1}}$ gives
\[
 M(r)\le C\sum_{j\ge0}2^{-2\sigma j}F(r_{j+1})^{1/p}
 \le C(1+M(r))^{1/p}\sum_{j\ge0}2^{-2\sigma j/p'}.
\]
Thus $M(r)$ and $F(r)$ are uniformly bounded. In both cases,
letting $r\to 0$ yields $u^p\in L^1_{\rm loc}(B_1)$.

Finally, let $\phi\in C_c^\infty(B_1)$. Applying Lemma~\ref{test} to
$\phi(r\,\cdot)\eta$ gives
\[
 \|\op(\phi\eta_r)\|_{L^{p'}(\R^n)}\le C_\phi,\qquad
 |\op(\phi\eta_r)(x)|\le C_\phi r^n|x|^{-n-2\sigma}\quad (|x|\ge2r).
\]
Consequently,  
by boundedness and almost everywhere convergence, $$\op(\phi\eta_r)\rightharpoonup0 \text{ in } L^{p'}(B_{1/2}).$$ We can now pair
this limit with $u\in L^p(B_{1/2})$. Outside $B_{1/2}$, the error
vanishes for integer $\sigma$ and is $O_\phi(r^n)$ otherwise by
\eqref{tails}. Testing with $\phi(1-\eta_r)$ and letting $r\to 0$
proves the distributional identity in $B_1$.
\end{proof}

For $0<\beta<n$, let $\Phi_\beta(x)=\kappa_\beta |x|^{\beta-n}$ and
$I_\beta f=\Phi_\beta*f$ for $f\in L^1(\R^n)$ with compact support.
We recall two identities for the Riesz potentials. Denote the heat
kernel by $G_s(x)=(4\pi s)^{-n/2}\exp(-|x|^2/(4s))$. A change of
variables gives
\begin{equation}\label{heat}
 \Phi_\beta(x)=\frac{1}{\Gamma(\beta/2)}
       \int_0^\infty s^{\beta/2-1}G_s(x)\dd s,\qquad x\ne0.
\end{equation}
For $\beta,\lambda>0$ and $\beta+\lambda<n$, using
$G_s*G_t=G_{s+t}$ and setting $\tau=s+t$, $z=s/(s+t)$, we obtain
\begin{align*}
 (\Phi_\beta*\Phi_\lambda)(x)
 &=\frac{\int_0^1z^{\beta/2-1}(1-z)^{\lambda/2-1}\dd z}
        {\Gamma(\beta/2)\Gamma(\lambda/2)}
   \int_0^\infty\tau^{(\beta+\lambda)/2-1}G_\tau(x)\dd\tau\\
 &=\Phi_{\beta+\lambda}(x),\qquad x\ne0.
\end{align*}
Moreover, for any real $k$ with $0<2k\le\beta$,
\begin{equation}\label{riesz}
 (-\Delta)^k I_\beta f=I_{\beta-2k}f
 \quad\text{in }\mathcal D'(\R^n),\qquad I_0f=f.
\end{equation}
Indeed, for $\varphi\in C_c^\infty(\R^n)$, inserting the Fourier
representation of $G_s*((-\Delta)^k\varphi)$ into \eqref{heat} gives
\[
 \big(\Phi_\beta*((-\Delta)^k\varphi)\big)(x)
  =\frac{1}{(2\pi)^n}\int_{\R^n}e^{ix\cdot\xi}
             |\xi|^{2k-\beta}\widehat\varphi(\xi)\dd\xi
  = I_{\beta-2k}\varphi(x).
\]
The integrations can be interchanged since
$|\xi|^{2k-\beta}|\widehat\varphi(\xi)|$ is integrable. Also,
$G_s*|(-\Delta)^k\varphi|$ is bounded by $C\min\{1,s^{-n/2}\}$,
as $(-\Delta)^k\varphi$ is bounded and integrable by Lemma~\ref{test}
applied with order $k$. Integrating against $f$ and using Fubini's
theorem yields \eqref{riesz}.\\

\begin{lemma}\label{representation}
For any $0<R<1$, there exists $h\in C^\infty(B_R)$ such that
\begin{equation}\label{rep}
 u(x)=\kappa_{2\sigma}\int_{B_R}\frac{u(y)^p}{|x-y|^{n-2\sigma}}\dd y+h(x),
 \qquad x\in B_R\setminus\{0\}.
\end{equation}
\end{lemma}

\begin{proof}
Let $f=\ind_{B_R}u^p$ and $h=u-I_{2\sigma} f$. By Lemma~\ref{extension}
and \eqref{riesz}, one has 
$$\op h=0 \text{ in } \mathcal D'(B_R).$$
If $\sigma$ is an integer,
the smoothness of $h$ follows from interior elliptic regularity.
If $\sigma$ is not an integer, we have $h\in\tail{\sigma}$ since $I_{2\sigma} f$
is locally integrable and $I_{2\sigma} f(x)=O(|x|^{2\sigma-n})$ at infinity.

We give a direct proof of the smoothness in the latter case.
For $0<\rho<R$, choose an even function $\zeta\in C_c^\infty(B_\rho)$
which is identically one near $0$. Set $P=\zeta\Phi_{2\sigma}$. Then
\[
 \op P=\delta_0+G,\qquad G=-\op\big((1-\zeta)\Phi_{2\sigma}\big).
\]
Here $\op\Phi_{2\sigma}=\delta_0$ follows from the test function identity
preceding the lemma with $\beta=2\sigma$ and $k=\sigma$.
We claim that $G$ is smooth and, for every multi-index $\nu$,
\begin{equation}\label{Gdecay}
 |\partial^\nu G(x)|\le C_\nu |x|^{-n-2\sigma-|\nu|},\qquad |x|\ge2\rho.
\end{equation}
In fact, near any fixed point, we decompose $(1-\zeta)\Phi_{2\sigma}$
into a smooth function with compact support and a function vanishing
in a neighborhood of the point. The image of the first function under
$\op$ is smooth by Fourier inversion. For the second function, the kernel
is a constant multiple of $|x-y|^{-n-2\sigma}$ away from the diagonal,
as in Lemma~\ref{test}, so we may differentiate under the integral.
For $|x|\ge2\rho$ we use $G(x)=\op P(x)$ and
$P\in L^1(\R^n)$ supported in $B_\rho$ to get \eqref{Gdecay}.

For any $\varphi\in C_c^\infty(B_{R-\rho})$, we have
$P*\varphi\in C_c^\infty(B_R)$ and
$\op(P*\varphi)=\varphi+G*\varphi$. Testing the equation of $h$ with
$P*\varphi$ and using the evenness of $G$ gives
\[
 0=\int_{\R^n}h(\varphi+G*\varphi)\dd x
   =\int_{\R^n}(h+G*h)\varphi\dd x .
\]
By \eqref{Gdecay} and $h\in\tail{\sigma}$, the convolution $G*h$ is
smooth in $B_{R-\rho}$. Since $\rho$ is arbitrary, $h$ is smooth in
$B_R$. Finally, the density $f$ is locally bounded in $B_R\setminus\{0\}$.
The local integrability of the kernel then gives the continuity of
$I_{2\sigma} f$ in $B_R\setminus\{0\}$. Thus \eqref{rep} holds pointwise.
\end{proof}

It also follows from \eqref{rep} that $u\in C^\infty(B_1\setminus\{0\})$.
Indeed, near any $x_0\in B_R\setminus\{0\}$, we may write
$$u=I_{2\sigma}(\chi u^p)+H,$$ where
$\chi\in C_c^\infty(B_R\setminus\{0\})$ equals one near $x_0$
and $H$ is smooth there. If $2\sigma>1$, the potential gains one
continuous derivative since $\nabla\Phi_{2\sigma}\in L^1_{\rm loc}(\R^n)$.
If $2\sigma\le1$, the potential estimates in~\cite{Stinga} first give
local H\"older continuity and then a gain of $2\sigma$ derivatives
in the H\"older scale, avoiding integer exponents.
Since $u>0$, we can iterate these estimates by transferring
derivatives to the localized density.

\section{Asymptotic analysis near the origin}
\label{sec:asymptotics}

We first show that either Theorem~\ref{main}(i) holds or
$$r^{n-2\sigma}t^a u(r\theta)\to A$$ uniformly in $\theta$ as $r\to0$. Fix $R=e^{-T_0}\in(0,1)$ in \eqref{rep}.
For $r=e^{-t}\le R$, set
\[
 F(t)=\int_{B_r}u(y)^p\dd y,\qquad
 B(t)=r^n\int_{\Sph}u(r\theta)^p\dd\theta.
\]
Here $\dd\theta$ denotes surface measure, with counting measure on
$\mathbb S^0$ when $n=1$. Polar coordinates give
\begin{equation}\label{Fmass}
 F(t)=\int_t^\infty B(s)\dd s.
\end{equation}
To estimate the contribution from $B_R\setminus B_r$ in \eqref{rep},
we introduce
\[
 E(t)=e^{-(n-2\sigma)t}+\int_{T_0}^t e^{-(n-2\sigma)(t-s)}B(s)\dd s,\qquad
 Y(t)=F(t)+E(t).
\]
Then
\begin{equation}\label{Ymass}
 Y(t)=r^{n-2\sigma}+\int_{B_R}\min\left\{1,\left(\frac{r}{|y|}\right)^{n-2\sigma}\right\}
                       u(y)^p\dd y.
\end{equation}
By Lemma~\ref{extension} and dominated convergence, $Y(t)\to0$ as
$t\to\infty$. Differentiating the above quantities, one obtains
\[
 F'=-B,\qquad E'=B-(n-2\sigma)E,\qquad Y'=-(n-2\sigma)E.
\]
In particular, $-(n-2\sigma)Y\le Y'\le0$, which implies
\begin{equation}\label{y}
 e^{-(n-2\sigma)\ell}Y(t)\le Y(t+\ell)\le Y(t),\qquad \ell\ge0.
\end{equation}

\begin{lemma}\label{annular}
There exists $C>0$ such that for all sufficiently large $t$,
\begin{equation}\label{annbound}
 r^{n-2\sigma}\max_{\theta\in\Sph}u(r\theta)\le C Y(t),\qquad B(t)\le CY(t)^p.
\end{equation}
\end{lemma}

\begin{proof}
We first observe that for $g\in L^1(\R^n)\cap L^\infty(\R^n)$,
\begin{equation}\label{split}
 \|I_{2\sigma} g\|_\infty\le C\|g\|_1^{2\sigma/n}\|g\|_\infty^{(n-2\sigma)/n}.
\end{equation}
Indeed, splitting the integral into $|x-y|<b$ and $|x-y|\ge b$ gives
\[
 |I_{2\sigma} g(x)|\le C b^{2\sigma}\|g\|_\infty+C b^{2\sigma-n}\|g\|_1.
\]
For $g\not\equiv0$, we take $b=(\|g\|_1/\|g\|_\infty)^{1/n}$.

Let $\mathcal A=\{z\in\R^n:1/2<|z|<2\}$ and $0<r<R/4$. Set
\[
 v(z)=r^{n-2\sigma} u(rz),\qquad \delta(z)=\operatorname{dist}(z,\partial\mathcal A),
 \qquad M=\sup_{z\in\mathcal A}\delta(z)^{n-2\sigma} v(z).
\]
For each fixed $r$, $M$ is finite by the continuity of $u$ away from
the origin. For $z\in\mathcal A$, take $\rho=\delta(z)/2$ and write
\[
 v(z)=\kappa_{2\sigma}\int_{B_R}|z-y/r|^{2\sigma-n}u(y)^p\dd y+r^{n-2\sigma} h(rz).
\]
On the set $|z-y/r|\ge\rho$, we have
\[
 |z-y/r|^{2\sigma-n}\le C\rho^{2\sigma-n}
                 \min\{1,(r/|y|)^{n-2\sigma}\}.
\]
In fact, for $|y|\le4r$ we use the lower bound $\rho$, while for
$|y|>4r$ we have $|z-y/r|\ge |y|/(2r)$. Since $h$ is bounded on
$B_{R/2}$, this part of the integral together with $r^{n-2\sigma} h(rz)$ is
bounded in absolute value by $C\rho^{2\sigma-n}Y(t)$.

In the remaining integral, the change of variables $y=rw$
gives $I_{2\sigma} g(z)$ with $g=\ind_{B_\rho(z)}v^p$.
For $w\in B_\rho(z)$, one has $\delta(w)\ge\rho$ and thus
\[
 \|g\|_\infty\le M^p\rho^{-n},\qquad
 \|g\|_1\le\int_{\mathcal A}v^p\dd w
   =\int_{r\mathcal A}u^p\dd y=:\varepsilon_r\longrightarrow0
\]
by Lemma~\ref{extension}. It follows from \eqref{split} that
\[
 v(z)\le C\rho^{2\sigma-n}Y(t)+C\varepsilon_r^{2\sigma/n}M\rho^{2\sigma-n}.
\]
Multiplying by $\delta(z)^{n-2\sigma}$ and taking the supremum over $\mathcal A$,
we obtain $$M\le CY(t)+C\varepsilon_r^{2\sigma/n}M.$$ For sufficiently small
$r$ this yields $M\le CY(t)$. Since $\delta(\theta)=1/2$ for all
$\theta\in\Sph$, the first estimate in \eqref{annbound} follows.
The second follows by integration on $\Sph$.\\
\end{proof}

\begin{proposition}\label{firstasymptotic}
Either Theorem~\ref{main}(i) holds or
\[
 \lim_{x\to0}|x|^{n-2\sigma}\left(\log\frac1{|x|}\right)^a u(x)=A.
\]
In the latter case, $r^{n-2\sigma}u(r\theta)\sim\kappa_{2\sigma}F(t)$
uniformly in $\theta\in\Sph$ as $t\to\infty$.
\end{proposition}

\begin{proof}
We first show that the ratio $z(t)=E(t)/Y(t)$ converges to either
$0$ or $1$. Indeed, $0<z(t)<1$ and
\[
 z'(t)=\frac{B(t)}{Y(t)}-(n-2\sigma)z(t)(1-z(t)),\qquad
 0\le\frac{B(t)}{Y(t)}\le CY(t)^{p-1}\longrightarrow0
\]
by Lemma~\ref{annular}. If $\liminf_{t\to\infty}z(t)<1$, choose
$0<\varepsilon<1/2$ such that $\liminf_{t\to\infty}z(t)<1-\varepsilon$.
For $t$ sufficiently large,
\[
 z'(t)\le-\frac{n-2\sigma}{2}\varepsilon(1-\varepsilon)
 \quad\text{whenever }\varepsilon\le z(t)\le1-\varepsilon.
\]
Take such $t$ with $z(t)<1-\varepsilon$. The above inequality implies
that $z$ reaches the region $z\le\varepsilon$ in finite time and  remains there. Since $\varepsilon$ can be arbitrarily small, we conclude that $z(t)\to0$.

\medskip
\noindent\textit{Case 1. $z(t)\to1$.}
Choose $\mu$ such that $(n-2\sigma)/p<\mu<n-2\sigma$. We have
$$(\log Y)'=-(n-2\sigma)z\le-\mu$$ for all large $t$, and hence
$Y(t)\le Ce^{-\mu t}$. By \eqref{annbound} and \eqref{Fmass},
\[
 B(t)\le Ce^{-p\mu t},\qquad F(t)\le Ce^{-p\mu t}.
\]
Since $p\mu>n-2\sigma$, we further obtain
\[
 E(t)=e^{-(n-2\sigma)t}\left(1+\int_{T_0}^te^{(n-2\sigma)s}B(s)\dd s\right)\le Ce^{-(n-2\sigma)t}.
\]
Applying Lemma~\ref{annular} again, we get
$u(r\theta)\le Cr^{2\sigma-n}Y(t)\le C$.
Since $u^p$ is bounded near $0$ and $\Phi_{2\sigma}$ is locally
integrable, the potential in \eqref{rep} is continuous at $0$.
Thus $u$ extends continuously across $0$. Together with
Lemma~\ref{extension}, this proves Theorem~\ref{main}(i).

\medskip
\noindent\textit{Case 2. $z(t)\to0$.}
In this case $E(t)=o(F(t))$ and $Y(t)\sim F(t)$. For each fixed
$\ell>0$, by \eqref{y} and \eqref{annbound},
\[
 0\le F(t)-F(t+\ell)=\int_t^{t+\ell}B(s)\dd s
 \le C\ell Y(t)^p=o(F(t)).
\]
We claim that
\begin{equation}\label{wfirst}
 r^{n-2\sigma}u(r\theta)=\kappa_{2\sigma} F(t)(1+o(1))
 \qquad\text{uniformly in }\theta\in\Sph.
\end{equation}
For any fixed $0<\delta<1/2$, split the integral in \eqref{rep} into
three parts. In $B_{\delta r}$, $|\theta-y/r|^{2\sigma-n}=1+O(\delta)$
uniformly in $\theta$. It follows that
\[
 \int_{B_{\delta r}}|\theta-y/r|^{2\sigma-n}u(y)^p\dd y
   =(1+O(\delta))F\left(t+\log\frac1\delta\right).
\]
The integral over $B_R\setminus B_{2r}$ is bounded by
$C\int_{B_R\setminus B_{2r}}(r/|y|)^{n-2\sigma} u(y)^p\dd y\le CE(t)$.
Also, one has
$$r^{n-2\sigma}|h(r\theta)|\le CE(t).$$

It remains to estimate the integral on $B_{2r}\setminus B_{\delta r}$.
For $\delta\le |w|\le2$, by Lemma~\ref{annular} and \eqref{y},
\[
 r^{n-2\sigma}u(rw)
 \le C|w|^{2\sigma-n}Y(t-\log|w|)
 \le C_\delta Y(t).
\]
Consequently, changing variables $y=rw$ yields
\begin{align*}
 \int_{B_{2r}\setminus B_{\delta r}}|\theta-y/r|^{2\sigma-n}u(y)^p\dd y
 &\le C_\delta Y(t)^p\int_{B_2}|\theta-w|^{2\sigma-n}\dd w\\
 &\le C_\delta Y(t)^p=o(F(t)).
\end{align*}
Here we used $n-2\sigma<n$. Combining these estimates, we have
\[
 \limsup_{t\to\infty}\max_{\theta\in\Sph}
 \left|\frac{r^{n-2\sigma}u(r\theta)}{\kappa_{2\sigma} F(t)}-1\right|\le C\delta,
\]
where $C$ is independent of $\delta$. Letting $\delta\to0$ proves
\eqref{wfirst}.

Finally, by \eqref{Fmass} and \eqref{wfirst},
\[
 -F'(t)=r^n\int_{\Sph}u(r\theta)^p\dd\theta
       =\omega\kappa_{2\sigma}^p F(t)^p(1+o(1)).
\]
Thus $(F^{1-p})'=(p-1)\omega\kappa_{2\sigma}^p(1+o(1))$. Integrating and using
\eqref{wfirst} once more, we obtain
\begin{equation}\label{massasymptotics}
 F(t)^{1-p}\sim(p-1)\omega\kappa_{2\sigma}^p t,\qquad
 r^{n-2\sigma}u(r\theta)\sim\kappa_{2\sigma}\big((p-1)\omega\kappa_{2\sigma}^p t\big)^{-a}=At^{-a}.
\end{equation}
Since $r^{2\sigma-n}t^{-a}\to\infty$ as $r\to0$,
\eqref{massasymptotics} rules out Theorem~\ref{main}(i).\\
\end{proof}

\section{Logarithmic corrections and the super polyharmonic property}
\label{sec:correction}

Throughout this section,  the origin is assumed to be a nonremovable singularity.
By Proposition~\ref{firstasymptotic}, one has 
$$r^{n-2\sigma}u(r\theta)\sim\kappa_{2\sigma}F(t)$$ uniformly in
$\theta$ as $t\to\infty$. To determine the logarithmic corrections
in \eqref{expansion}, we compute the next term in this relation.

%\subsection{An integral identity for the Riesz kernel}

Let $\dd\mu(\eta)=\omega^{-1}\dd\eta$ be the normalized surface measure
on $\Sph$ and write $$\avg{g}=\int_{\Sph}g(\eta)\dd\mu(\eta).$$
For $0<\beta<n$, $v\ne0$ and $g\in C(\Sph)$, we separate the
contribution of the spherical mean by writing
\begin{equation}\label{HKdef}
 \int_{\Sph}\frac{g(\eta)}{|\theta-e^v\eta|^{n-\beta}}\dd\mu(\eta)
 =\ind_{\{v<0\}}\avg{g}
 +\int_{\Sph}\left(\frac{1}{|\theta-e^v\eta|^{n-\beta}}
             -\ind_{\{v<0\}}\right)g(\eta)\dd\mu(\eta).
\end{equation}
Given a kernel $J(v,\theta,\eta)$, we use the notation
\[
 [J(v)g](\theta)=\int_{\Sph}J(v,\theta,\eta)g(\eta)\dd\mu(\eta),
 \quad
 \|J(v)\|_*=\sup_{\theta\in\Sph}
           \int_{\Sph}|J(v,\theta,\eta)|\dd\mu(\eta).
\]
When $\beta\le1$, the angular integrals in \eqref{HKdef} need not
be finite at $v=0$.

\begin{lemma}\label{kernel}
For $0<\beta<n$ and $0<\varepsilon<\min\{1,n-\beta\}$, we have
\begin{equation}\label{Hmoment}
 \int_{\R}e^{\varepsilon|v|}\sup_{\theta\in\Sph}
 \int_{\Sph}\left|\frac{1}{|\theta-e^v\eta|^{n-\beta}}
                    -\ind_{\{v<0\}}\right|\dd\mu(\eta)\dd v<\infty.
\end{equation}
Moreover, for every $\theta\in\Sph$,
\begin{equation}\label{D}
 \begin{aligned}
 D_\beta
 &:=\int_\R\int_{\Sph}\left(\frac{1}{|\theta-e^v\eta|^{n-\beta}}
               -\ind_{\{v<0\}}\right)\dd\mu(\eta)\dd v\\
 &=\frac12\left(\psi(1)+\psi\left(\frac n2\right)
 -\psi\left(\frac{n-\beta}2\right)-\psi\left(\frac{\beta}2\right)\right),
 \end{aligned}
\end{equation}
where \(\psi\) is the digamma function, defined by \(\psi=\Gamma'/\Gamma\).
\end{lemma}

\begin{proof}
For $v<-1$, the mean value theorem gives
$$\big||\theta-e^v\eta|^{\beta-n}-1\big|\le Ce^v.$$ 
For $v>1$, we have
$$|\theta-e^v\eta|^{\beta-n}\le Ce^{-(n-\beta)v}.$$ Both estimates are
uniform in $\theta$ and $\eta$. It remains to consider $|v|\le1$.
By rotation invariance, the integral of $|\theta-e^v\eta|^{\beta-n}$
in $\eta$ is independent of $\theta$. Setting $y=e^v\eta$, we obtain
\[
 \int_{-1}^1\int_{\Sph}\frac{\dd\mu(\eta)}{|\theta-e^v\eta|^{n-\beta}}\dd v
 =\frac1\omega\int_{e^{-1}<|y|<e}
       \frac{\dd y}{|\theta-y|^{n-\beta}|y|^n}<\infty.
\]
This proves \eqref{Hmoment} for all $\beta\in(0,n)$, including the
case $n=1$.

For $0<z<n-\beta$, using the same change of variables and the
convolution identity following \eqref{heat}, we get
\begin{align*}
 M_\beta(z)
 &:=\int_\R e^{zv}\int_{\Sph}
       \frac{\dd\mu(\eta)}{|\theta-e^v\eta|^{n-\beta}}\dd v\\
 &=\frac1\omega\int_{\R^n}
     \frac{\dd y}{|\theta-y|^{n-\beta}|y|^{n-z}}
 =\frac{(\Phi_\beta*\Phi_z)(\theta)}{\omega\kappa_\beta\kappa_z}
 =\frac{\kappa_{\beta+z}}{\omega\kappa_\beta\kappa_z}.
\end{align*}
By \eqref{Hmoment} and dominated convergence, we obtain
\[
 D_\beta=\lim_{z\downarrow0}\left(M_\beta(z)-\frac1z\right).
\]
Substituting the expressions for $\omega$ and $\kappa_\beta$, we obtain
\[
 zM_\beta(z)=
 \frac{\Gamma(n/2)\Gamma((n-\beta-z)/2)
       \Gamma(1+z/2)\Gamma(\beta/2)}
 {\Gamma((n-\beta)/2)\Gamma((n-z)/2)\Gamma((\beta+z)/2)}.
\]
The right-hand side extends smoothly to $z=0$ with value one. Its
derivative at $0$ is therefore equal to its logarithmic derivative
at $0$, which is precisely the right-hand side of \eqref{D}.
\end{proof}

%\subsection{A refined estimate for the potential}
The following estimate is essential for determining both correction terms in \eqref{expansion}.

\begin{lemma}\label{refinedlemma}
Let $r=e^{-t}$ and $$F(t)=\int_{B_r}u(y)^p\dd y.$$ Write
$\kappa=\kappa_{2\sigma}$ and $c=\omega\kappa^p D_{2\sigma}$.
Then
\begin{equation}\label{Wrefined}
 r^{n-2\sigma}u(r\theta)=\kappa F(t)
 \left(1+cF(t)^{p-1}+O(F(t)^{2p-2})\right)
\end{equation}
uniformly in $\theta\in\Sph$ as $t\to\infty$.
\end{lemma}

\begin{proof}
Set $w(t,\theta)=r^{n-2\sigma}u(r\theta)$.
We have $$e^{-ns}u(e^{-s}\eta)^p=w(s,\eta)^p.$$ Changing variables
$y=e^{-s}\eta$ in \eqref{rep} and applying \eqref{HKdef}, we obtain
\begin{equation}\label{potential}
\begin{aligned}
 \frac{w(t,\theta)}{\kappa}-F(t)
 &=\omega\int_{T_0}^\infty\int_{\Sph}
 \left(|\theta-e^{t-s}\eta|^{2\sigma-n}-\ind_{\{s>t\}}\right)
 w(s,\eta)^p\dd\mu(\eta)\dd s\\
 &\quad+O(r^{n-2\sigma}).
\end{aligned}
\end{equation}
Here the term with $\ind_{\{s>t\}}$ accounts for $F(t)$ since
$s>t$ corresponds to $|y|<r$.

For $s\le t/2$, the kernel is $O(e^{-(n-2\sigma)t/2})$, so this
part of the integral is bounded in absolute value by
$Ce^{-(n-2\sigma)t/2}F(T_0)$. For $s\ge t/2$, \eqref{massasymptotics}
gives $w(s,\eta)\le Cs^{-a}\le CF(t)$. Thus \eqref{Hmoment} yields
\begin{equation}\label{roughW}
 w(t,\theta)=\kappa F(t)+O(F(t)^p)
\end{equation}
uniformly in $\theta$.

To refine this estimate, note that for $s\ge t/2$ we have
$$|F(s)-F(t)|\le C|s-t|F(t)^p$$ by \eqref{Fmass} and the bound on $w$.
Applying \eqref{roughW} at $s$ and using $F(s)\le CF(t)$, we get
\[
 |w(s,\eta)-\kappa F(t)|\le C(1+|s-t|)F(t)^p.
\]
The mean value theorem then gives
\begin{equation}\label{refined}
 w(s,\eta)^p=\kappa^p F(t)^p
 +O\bigl((1+|s-t|)F(t)^{2p-1}\bigr).
\end{equation}
Substitute \eqref{refined} into \eqref{potential} for $s\ge t/2$.
By \eqref{Hmoment}, the kernel has a finite first absolute moment
in $v=t-s$, uniformly in $\theta$, so the integrated error is
$O(F(t)^{2p-1})$. For the main term, \eqref{Hmoment} and \eqref{D}
give, for some $\varepsilon>0$,
\[
 \int_{-\infty}^{t/2}\int_{\Sph}
 \left(|\theta-e^v\eta|^{2\sigma-n}-\ind_{\{v<0\}}\right)
 \dd\mu(\eta)\dd v
 =D_{2\sigma}+O(e^{-\varepsilon t/2}).
\]
As $F(t)\asymp t^{-a}$, the exponential errors are
$o(F(t)^{2p-1})$. This proves \eqref{Wrefined}.\\
\end{proof}

\begin{proof}[Completion of the proof of Theorem~\ref{main}]
By Lemma~\ref{extension} and Proposition~\ref{firstasymptotic}, it remains
to determine the logarithmic corrections in the nonremovable case.

With $\kappa$ and $c$ as in Lemma~\ref{refinedlemma}, set
$c_0=(p-1)\omega\kappa^p$ and $c_1=pc$.
By \eqref{Fmass},
\[
 -F'(t)=\int_{\Sph}\bigl(r^{n-2\sigma}u(r\theta)\bigr)^p\dd\theta.
\]
Substituting \eqref{Wrefined} gives
\begin{equation}\label{Zode}
 (F^{1-p})'=-(p-1)F^{-p}F'
 =c_0\left(1+c_1 F^{p-1}+O(F^{2p-2})\right).
\end{equation}
Since $F(t)^{1-p}\sim c_0t$ by \eqref{massasymptotics}, we first
obtain $(F^{1-p})'=c_0+O(1/t)$ and hence
$F(t)^{1-p}=c_0t+O(\log t)$. Substituting this estimate back into
\eqref{Zode} yields
\[
 (F^{1-p})'=c_0+\frac{c_1}{t}
 +O\left(\frac{\log t}{t^2}\right).
\]
Since the error is integrable at infinity, there exists $C_u\in\R$
such that
\begin{equation}\label{Zconstant}
 F(t)^{1-p}=c_0t+c_1\log t+C_u+O\left(\frac{\log t}{t}\right).
\end{equation}

We expand \eqref{Zconstant} to obtain
\[
 F(t)=(c_0t)^{-a}
 \left(1-\frac{a(c_1\log t+C_u)}{c_0t}
 +O\left(\frac{(\log t)^2}{t^2}\right)\right).
\]
Substituting this expansion into \eqref{Wrefined} and using
$\kappa c_0^{-a}=A$, we obtain \eqref{expansion} with
\[
 q=\frac{ac_1}{c_0}=a(a+1)D_{2\sigma},\qquad
 b_u=\frac{c-aC_u}{c_0}.
\]
In particular,
\begin{equation}\label{buniqueness}
 b_u=\lim_{r\to0}\left[
       t\left(\frac{r^{n-2\sigma}t^a u(r\theta)}{A}-1\right)+q\log t\right]
\end{equation}
uniformly in $\theta$, which proves the uniqueness of $b_u$. Since the
logarithmic variable for $\lambda r$ is $t-\log\lambda$, expanding
$(t-\log\lambda)^{-a}$ at $t$ also gives \eqref{scaling}.\\
\end{proof}
It remains to prove Corollary~\ref{sign}.
\begin{proof}[Proof of Corollary~\ref{sign}]
If $\sigma$ is an integer, the case $k=\sigma$ follows from
\eqref{model}. Fix $0<k<\sigma$ as in the statement and set
$\beta=2\sigma-2k$. For integer $k$, \eqref{riesz} and \eqref{rep} 
give
\begin{equation}\label{lowerrep}
 (-\Delta)^k u=I_\beta(\ind_{B_R}u^p)+(-\Delta)^k h
 \quad\text{in }B_R\setminus\{0\},
\end{equation}
where $(-\Delta)^k h$ is smooth throughout $B_R$.

For noninteger $k$, define $h=u-I_{2\sigma}(\ind_{B_R}u^p)$ on the whole space.
The additional assumption $u\in\tail{k}$ and the decay of
$I_{2\sigma}(\ind_{B_R}u^p)$ imply $h\in\tail{k}$. To see that $(-\Delta)^k h$ is smooth near $0$,
choose $\zeta\in C_c^\infty(B_R)$ with $\zeta=1$ in $B_{R/2}$. The
function $(-\Delta)^k(\zeta h)$ is smooth by Fourier inversion. For
$x\in B_{R/4}$ the remaining term is a constant multiple of
\[
 \int_{\R^n\setminus B_{R/2}}
          \frac{(1-\zeta(y))h(y)}{|x-y|^{n+2k}}\dd y .
\]
The integral and all its derivatives converge locally uniformly by the
assumption on $h$. This proves \eqref{lowerrep} near the origin also
for noninteger $k$. The identity holds pointwise away from $0$ by the
local continuity of $I_\beta(\ind_{B_R}u^p)$ there and the interior
smoothness of $u$.

The argument for \eqref{wfirst} gives, uniformly in $\theta$,
\[
 r^{n-\beta}I_\beta(\ind_{B_R}u^p)(r\theta)
 =\kappa_\beta F(t)(1+o(1)).
\]
Indeed, for fixed $0<\delta<1/2$, the kernel $|\theta-y/r|^{\beta-n}$
is $1+O(\delta)$ on $B_{\delta r}$, where the mass is asymptotic to
$F(t)$ by \eqref{massasymptotics}. On $B_R\setminus B_{2r}$, the
kernel is bounded by $|\theta-y/r|^{2\sigma-n}$, so this region
still contributes $o(F(t))$. On the intervening annulus, setting
$y=rz$ gives a bound of
$$C_\delta F(t)^p\int_{B_2}|\theta-z|^{\beta-n}\dd z=o(F(t))$$
since $\beta>0$. Letting $t\to\infty$ and then $\delta\to0$ gives
the claim.

By \eqref{massasymptotics}, $r^{n-\beta}=o(F(t))$. Thus
\eqref{wfirst} and \eqref{lowerrep} yield
\[
 \lim_{x\to0}\frac{|x|^{2k}(-\Delta)^k u(x)}{u(x)}
 =\frac{\kappa_{2\sigma-2k}}{\kappa_{2\sigma}}>0.
\]
This proves positivity for each $k$, with a common radius for the
finitely many integer orders.\\
\end{proof}

\begin{remark}\label{vanish}
The sign of $q$ in \eqref{expansion} depends on both $n$ and
$\sigma$. For $\sigma=1$, we have $q=n/4$.
For $\sigma=2$, $q>0$ if $5\le n\le7$ and $q<0$ if $n\ge8$.
As a function of $\sigma\in(0,n/2)$, $q$ is positive for $n\le7$
and, for $n\ge8$, has exactly two zeros and is negative precisely
between them.\\
\end{remark}

\section{Asymptotic symmetry and comparison of singular solutions}\label{sec:fine}

Throughout this section, we assume that the origin is a nonremovable
singularity. We study $u-\bar u$ and $u-v_\lambda$ simultaneously.
After multiplication by $r^{n-2\sigma}$, the two differences satisfy
linear integral equations. The coefficients $b_0(t,\theta)$ and
$b_1(t,\theta)$ in these equations are both asymptotic to $(a+1)/t$
uniformly in $\theta$ as $t\to\infty$ (see \eqref{lin} below). The different orders in
\eqref{angular} and \eqref{matched} come from the first two terms in
the expansion of the kernel when $|y|$ is large compared with $|x|$.

%\subsection{Integral equations for the differences}

Let $X=C(\Sph)$ be endowed with the supremum norm $\|\cdot\|_\infty$.
For $z\in X$, set
\[
 P_0z=\int_{\Sph}z(\eta)\dd\mu(\eta),\qquad
 (P_1z)(\theta)=n\int_{\Sph}(\theta\cdot\eta)z(\eta)\dd\mu(\eta),
\]
where we identify $P_0z$ with a constant function on $\Sph$.
Since
\[
 \int_{\Sph}\eta_i\dd\mu(\eta)=0,\qquad
 \int_{\Sph}\eta_i\eta_k\dd\mu(\eta)=\frac{\delta_{ik}}n,
\]
$P_0$ and $P_1$ are bounded projections onto the constants and the
restrictions of linear functions to $\Sph$, respectively.
These identities also hold for $n=1$ with mass $1/2$ at each point
of $\mathbb S^0$.

For $v\ne0$ and $z\in X$, define
\begin{equation}\label{raw}
 [J_0(v)z](\theta)=\int_{\Sph}
 \frac{z(\eta)}{|\theta-e^v\eta|^{n-2\sigma}}\dd\mu(\eta),
 \qquad J_1(v)=(I-P_0)J_0(v).
\end{equation}
By rotation invariance, $J_0(v)$ maps constants to constants, so
$J_1(v)P_0=0$. Since $I-P_0$ annihilates the first term on the
right of \eqref{HKdef}, it follows from \eqref{Hmoment} that
\[
 \int_\R e^{\varepsilon|v|}\left(
 \|J_0(v)-\ind_{\{v<0\}}P_0\|_{X\to X}
 +\|J_1(v)\|_{X\to X}\right)\dd v<\infty
\]
for $0<\varepsilon<\min\{1,n-2\sigma\}$.
We shall also need the following estimates for $J_0$ and $J_1$.

\begin{lemma}\label{projectedkernel}
Let $\rho_0=1$ and $\rho_1=(n-2\sigma)/n$. For $j=0,1$, we have
\begin{equation}\label{tilted}
 e^{(n-2\sigma+j)v}J_j(v)=\rho_j\ind_{\{v>0\}}P_j+R_j(v),
\end{equation}
where, for some $\varepsilon>0$,
\[
 \int_{\R}e^{\varepsilon|v|}\|R_j(v)\|_{X\to X}\dd v<\infty.
\]
\end{lemma}

\begin{proof}
For $v>1$, by Taylor's expansion, we obtain
\begin{align}
 \frac{e^{(n-2\sigma)v}}{|\theta-e^v\eta|^{n-2\sigma}}
 &=\left(1-2e^{-v}\theta\cdot\eta+e^{-2v}\right)^{-(n-2\sigma)/2}\notag\\
 &=1+(n-2\sigma)e^{-v}\theta\cdot\eta+O(e^{-2v}),\label{farfieldK}
\end{align}
uniformly for $\theta,\eta\in\Sph$. Hence, for every $z\in X$,
\[
 \left\|e^{(n-2\sigma)v}J_0(v)z-P_0z-\frac{n-2\sigma}{n} e^{-v}P_1z\right\|_\infty
 \le Ce^{-2v}\|z\|_\infty.
\]
It follows that $\|R_0(v)\|_{X\to X}\le Ce^{-v}$. Applying $I-P_0$
to the expression on the left, we obtain
\[
 \left\|e^{(n-2\sigma)v}J_1(v)z-\frac{n-2\sigma}{n} e^{-v}P_1z\right\|_\infty
 \le Ce^{-2v}\|z\|_\infty.
\]
Multiplying both sides by $e^v$ gives the desired estimate for $R_1(v)$.

For $v<-1$, we have $|\theta-e^v\eta|^{2\sigma-n}=1+O(e^v)$ uniformly in
$\theta$ and $\eta$. Consequently,
\[
 \|R_0(v)\|_{X\to X}\le Ce^{(n-2\sigma)v},\qquad
 \|R_1(v)\|_{X\to X}\le Ce^{(n-2\sigma+2)v}.
\]
Finally, for $0<|v|\le1$, both operator norms are bounded by
$C(1+\|J_0(v)\|_{X\to X})$, which is integrable by Lemma~\ref{kernel}.
Combining the above estimates proves the lemma.
\end{proof}

Let $u$ and $v$ be two solutions as in Theorem~\ref{fine}. For
$\lambda>0$, set $v_\lambda(x)=\lambda^{n-2\sigma}v(\lambda x)$.
Then $v_\lambda$ satisfies \eqref{model} in
$B_{1/\lambda}\setminus\{0\}$. By \eqref{scaling}, the unique
$\lambda>0$ such that $b_{v_\lambda}=b_u$ is given by
\begin{equation}\label{chosenlambda}
 \lambda=\exp\left(\frac{b_u-b_v}{a}\right).
\end{equation}
Fix this $\lambda$. For $r=e^{-t}$, set
\begin{align*}
 X_0(t,\theta)&=r^{n-2\sigma}\big(u(r\theta)-v_\lambda(r\theta)\big),\\
 X_1(t,\theta)&=r^{n-2\sigma}\big(u(r\theta)-\bar u(r)\big).
\end{align*}
We write $X_j(t)=X_j(t,\cdot)\in X$ for $j=0,1$.

\begin{lemma}\label{differenceequations}
For all sufficiently large $T$ and each $j=0,1$, there exist
$b_j,g_j\in C([T,\infty),X)$ such that
\begin{equation}\label{diff}
 X_j(t)=g_j(t)+\int_T^\infty J_j(t-s)[b_j(s)X_j(s)]\dd s,
 \qquad t\ge T.
\end{equation}
Moreover,
\begin{equation}\label{lin}
 \left\|b_j(t)-\frac{a+1}{t}\right\|_\infty
 \le C\frac{\log t}{t^2},\qquad t\ge T,
\end{equation}
where $C$ is independent of $T$. Finally, there exists
$g_{j,*}\in\operatorname{Ran}P_j$ such that
\begin{equation}\label{gforcing}
 e^{(n-2\sigma+j)t}g_j(t)=g_{j,*}+O_T(e^{-t})
 \quad\text{in }X\quad\text{as }t\to\infty.
\end{equation}
Both $g_{j,*}$ and the constant in the remainder may depend on $T$.
\end{lemma}

\begin{proof}
Fix $0<R<\min\{1,1/\lambda\}$ and take $T$ sufficiently large that
$e^{-T}<R$. Splitting the integral in \eqref{rep} at $|y|=e^{-T}$
and writing $y=e^{-s}\eta$ in the inner ball, we obtain, for $t\ge T$,
\begin{equation}\label{eqT}
 r^{n-2\sigma}u(r\,\cdot)=r^{n-2\sigma}h_T(r\,\cdot)
 +\omega\kappa_{2\sigma}\int_T^\infty e^{-ns}J_0(t-s)
   \big[u(e^{-s}\,\cdot)^p\big]\dd s,
\end{equation}
where
\[
 h_T(x)=h(x)+\kappa_{2\sigma}
       \int_{B_R\setminus B_{e^{-T}}}\frac{u(y)^p}{|x-y|^{n-2\sigma}}\dd y.
\]
Let $\widehat h$ be the remainder in \eqref{rep} for $v_\lambda$ and
define $\widehat h_T$ by the same formula with $u$ and $h$ replaced
by $v_\lambda$ and $\widehat h$, respectively. Since $u$ and
$v_\lambda$ are bounded on the closed annulus, $h_T$ and $\widehat h_T$
are continuous on $\overline{B}_{e^{-T}}$ and smooth near $0$.

For $0<|x|<R$, set $$W_0(x)=v_\lambda(x), \ W_1(x)=\bar u(|x|).$$
For $j=0,1$, define
\[
 b_j(t,\theta)=p\omega\kappa_{2\sigma}r^{2\sigma}\int_0^1
 \big(\tau u(r\theta)+(1-\tau)W_j(r\theta)\big)^{p-1}\dd\tau.
\]
Then $b_j\in C([T,\infty),X)$ and the fundamental theorem of calculus gives
\[
 b_j(t,\theta)X_j(t,\theta)
 =\omega\kappa_{2\sigma}r^n\big(u(r\theta)^p-W_j(r\theta)^p\big),
\]
including at points where $X_j(t,\theta)=0$. By \eqref{expansion},
both $u(r\theta)$ and $W_j(r\theta)$ are of the form
$Ar^{2\sigma-n}t^{-a}(1+O(t^{-1}\log t))$, uniformly in $\theta$.
Substitution in the integral defining $b_j$ gives \eqref{lin}
with $C$ independent of $T$.

For $j=0$, we subtract the corresponding equation for $v_\lambda$
from \eqref{eqT}. For $j=1$, we apply $I-P_0$ to
\eqref{eqT}. Since $J_1(t-s)=(I-P_0)J_0(t-s)$ annihilates constants
on $\Sph$ for $s\ne t$, we may subtract $\bar u(e^{-s})^p$ from
$u(e^{-s}\,\cdot)^p$ inside the integral. In both cases, the identity
for $b_jX_j$ yields \eqref{diff} with
\begin{align*}
 g_0(t)&=r^{n-2\sigma}\big(h_T(r\,\cdot)-\widehat h_T(r\,\cdot)\big),\\
 g_1(t)&=r^{n-2\sigma}(I-P_0)\big[h_T(r\,\cdot)\big].
\end{align*}
Thus $g_j\in C([T,\infty),X)$. Expanding $h_T$ and $\widehat h_T$
at the origin, we obtain
\eqref{gforcing} with
\[
 g_{0,*}=h_T(0)-\widehat h_T(0),\qquad
 g_{1,*}(\theta)=\nabla h_T(0)\cdot\theta.
\]
The first function is constant and the second is linear in $\theta$,
so $P_jg_{j,*}=g_{j,*}$ for $j=0,1$.\\
\end{proof}

We record the following estimate, which will be used here and in Section~\ref{sec:construction}.
Suppose that a kernel $J$ satisfies
\[
 \int_{\R}e^{\varepsilon|v|}\|J(v)\|_*\dd v<\infty
\]
for some $\varepsilon>0$. For any $\nu\in\R$ and $t\ge T\ge1$, we have
\begin{equation}\label{weight}
 \int_T^\infty\|J(t-s)\|_*s^\nu\dd s\le C_\nu t^\nu,
\end{equation}
where $C_\nu$ is independent of $T$. Indeed, both $s/t$ and $t/s$ are
bounded by $1+|s-t|$ for $s,t\ge1$. It follows that the left hand side
of \eqref{weight} is at most
\[
 t^\nu\int_\R\|J(v)\|_*(1+|v|)^{|\nu|}\dd v.
\]
The same argument applies if $\|J(v)\|_*$ is replaced throughout by
the operator norm of $J(v)$ on $C(\Sph)$.

Set
\[
 \beta_j=(a+1)\rho_j,\qquad \beta_0=a+1,\qquad
 \beta_1=a.
\]
 For $r=e^{-t}$, recall that
\begin{align*}
 X_0(t,\theta)=r^{n-2\sigma}\big(u(r\theta)-v_\lambda(r\theta)\big),\qquad
 X_1(t,\theta)=r^{n-2\sigma}\big(u(r\theta)-\bar u(r)\big).
\end{align*}
We first establish the following decay estimates.

\begin{lemma}\label{exponentialdecay}
For $j=0,1$ and $t$ sufficiently large, we have
\[
 \|X_j(t)\|_\infty\le C e^{-(n-2\sigma+j)t}t^{\beta_j+1/2}.
\]
\end{lemma}

\begin{proof}
In \eqref{diff} of Lemma~\ref{differenceequations}, we regard $b_j$
and $g_j$ as given functions.
We first prove uniqueness in a space containing $X_j$. Then we
construct a solution of the same equation in a smaller space with
the desired decay.

\smallskip
\noindent\emph{Step 1. Uniqueness.}
For $Y\colon[T,\infty)\to X$ continuous, set
\[
 N_j(Y)=\sup_{t\ge T}t^{m_j}\|Y(t)\|_\infty,\qquad
 m_0=a+\frac32,\quad m_1=0.
\]
Since $b_{v_\lambda}=b_u$, \eqref{expansion} implies that
\[
 \|X_0(t)\|_\infty=O\left(t^{-a-2}(\log t)^2\right).
\]
Hence $N_0(X_0)<\infty$. By \eqref{expansion}, one has
$$\|X_1(t)\|_\infty\le 2r^{n-2\sigma}\max_{\theta\in\Sph}u(r\theta)
=O(t^{-a}),$$ so $N_1(X_1)<\infty$ as well.

Denote the integral operator in \eqref{diff} by $\mathcal A_j$, so that
\[
 (\mathcal A_jY)(t)=\int_T^\infty J_j(t-s)[b_j(s)Y(s)]\dd s .
\]
For $j=0$, applying \eqref{HKdef} to $J_0$ in \eqref{raw}
and using \eqref{lin}, we have
\begin{align*}
 \|(\mathcal A_0Y)(t)\|_\infty
 &\le (a+1+\varepsilon_T)N_0(Y)
        \int_t^\infty s^{-m_0-1}\dd s\\
 &\quad+C N_0(Y)\int_T^\infty\|J_0(t-s)-\ind_{\{s>t\}}P_0\|_{X\to X}s^{-m_0-1}\dd s\\
 &\le \left(\frac{a+1+\varepsilon_T}{m_0}
                 +\frac Ct\right)t^{-m_0}N_0(Y),
\end{align*}
where $\varepsilon_T\to0$ as $T\to\infty$ and we have used
\eqref{weight} in the last inequality. For $j=1$, $I-P_0$ eliminates
the first term on the right of \eqref{HKdef}. Thus
\[
 \|(\mathcal A_1Y)(t)\|_\infty
 \le C N_1(Y)\int_T^\infty\|J_1(t-s)\|_{X\to X}s^{-1}\dd s
 \le \frac Ct N_1(Y).
\]
Since $m_0>a+1$, for $T$ large enough there is a constant $\delta<1$
such that
\[
 N_j(\mathcal A_jY)\le\delta N_j(Y),\qquad j=0,1.
\]
Applying this inequality to the difference of any two solutions
of \eqref{diff} with finite $N_j$ proves uniqueness. Notice that
without the choice \eqref{chosenlambda}, the term of order $t^{-a-1}$
in $X_0$ would prevent us from using a weight with $m_0>a+1$.

\smallskip
\noindent\emph{Step 2. Existence in a smaller space.}
Making the change of unknown $U(t)=e^{(n-2\sigma+j)t}Y(t)$ in the equation
$Y=g_j+\mathcal A_jY$ and using \eqref{tilted}, we obtain
\begin{align}
 U(t)&=e^{(n-2\sigma+j)t}g_j(t)
   +\rho_j\int_T^t P_j[b_j(s)U(s)]\dd s \notag\\
 &\quad+\int_T^\infty R_j(t-s)[b_j(s)U(s)]\dd s .
 \label{eqU}
\end{align}
Notice that the integral involving $P_j$ is taken over $T<s<t$,
since the characteristic function in \eqref{tilted} vanishes for $t-s<0$.

In order to keep the coefficient of this integral in the estimates,
we endow $X$ with the equivalent norm
\[
 |z|_j=\|P_jz\|_\infty+\|(I-P_j)z\|_\infty.
\]
Then $\|z\|_\infty\le |z|_j\le C\|z\|_\infty$ and
$|P_jz|_j\le |z|_j$. Writing $$b_j(s)=(a+1)/s+(b_j(s)-(a+1)/s)$$
and applying the equivalence of the two norms only to the last
term, we obtain from \eqref{lin} that
\[
 |b_j(s)z|_j
 \le\frac{a+1}{s}|z|_j+C\frac{\log s}{s^2}|z|_j
 \le\frac{a+1+\varepsilon_T}{s}|z|_j,\qquad s\ge T,
\]
where $\varepsilon_T\to0$ as $T\to\infty$.

Put $\nu_j=\beta_j+1/2$ and consider the Banach space of continuous
functions $U\colon[T,\infty)\to X$ with finite norm
\[
 M_j(U)=\sup_{t\ge T}t^{-\nu_j}|U(t)|_j .
\]
By \eqref{gforcing}, the first term on the right-hand side of
\eqref{eqU} belongs to this space. The second term satisfies
\begin{align*}
 \left|\rho_j\int_T^tP_j[b_j(s)U(s)]\dd s\right|_j
 &\le \rho_j(a+1+\varepsilon_T)M_j(U)
       \int_T^t s^{\nu_j-1}\dd s\\
 &\le\frac{\beta_j+\rho_j\varepsilon_T}{\nu_j}t^{\nu_j}M_j(U).
\end{align*}
By Lemma~\ref{projectedkernel} and \eqref{weight}, the last term
is bounded by
\[
 C M_j(U)\int_T^\infty\|R_j(t-s)\|_{X\to X}s^{\nu_j-1}\dd s
 \le C t^{\nu_j-1}M_j(U).
\]
These integrals are continuous in $t$. Indeed, the contribution of
$|t-s|<\epsilon$ in the last integral tends to zero uniformly on
compact $t$-intervals by the local integrability of the operator norm.
On the remaining part the assertion follows by dominated convergence.

Since $\nu_j>\beta_j$, we may further increase $T$ so that
\[
 \frac{\beta_j+\rho_j\varepsilon_T}{\nu_j}+\frac CT<1 .
\]
Thus the right-hand side of \eqref{eqU} defines a contraction in the
above space. Let $U$ be its unique fixed point. Then the function
$Y(t)=e^{-(n-2\sigma+j)t}U(t)$ solves \eqref{diff} and satisfies $N_j(Y)<\infty$.
By Step~1, $Y=X_j$. This proves the lemma.\\
\end{proof}

\begin{proof}[Proof of Theorem~\ref{fine}]
By Lemma~\ref{exponentialdecay},
\begin{equation}\label{prelimU}
 e^{(n-2\sigma+j)t}\|X_j(t)\|_\infty=O(t^{\beta_j+1/2}).
\end{equation}
We shall prove that $t^{-\beta_j}e^{(n-2\sigma+j)t}X_j(t)$ converges
in $X$ as $t\to\infty$ and estimate the rate of convergence. To this
end, put
\[
 Z_j(t)=g_{j,*}+\rho_j\int_T^t e^{(n-2\sigma+j)s}P_j[b_j(s)X_j(s)]\dd s.
\]
Since $P_jg_{j,*}=g_{j,*}$, we have $P_jZ_j=Z_j$.

Suppose that $e^{(n-2\sigma+j)t}\|X_j(t)\|_\infty=O(t^\nu)$ for some
$\nu\in\R$. Since $e^{(n-2\sigma+j)t}X_j(t)$ satisfies \eqref{eqU},
we subtract $Z_j(t)$ from both sides and use \eqref{lin},
\eqref{gforcing} and \eqref{weight} to obtain
\begin{align}
 \|e^{(n-2\sigma+j)t}X_j(t)-Z_j(t)\|_\infty
 &\le C_T e^{-t}
  +C\int_T^\infty\|R_j(t-s)\|_{X\to X}s^{\nu-1}\dd s\notag\\
 &\le C_T t^{\nu-1}.\label{UminusZ}
\end{align}
On the other hand, differentiating $Z_j$, we obtain
\begin{align*}
 Z_j'(t)-\frac{\beta_j}{t}Z_j(t)
 &=\frac{\beta_j}{t}P_j\big[e^{(n-2\sigma+j)t}X_j(t)-Z_j(t)\big]\\
 &\quad+\rho_j e^{(n-2\sigma+j)t}P_j\left[\left(b_j(t)-\frac{a+1}{t}\right)X_j(t)\right].
\end{align*}
It follows from \eqref{lin} and \eqref{UminusZ} that
\begin{equation}\label{limitODE}
 \left\|\frac{d}{dt}\left(t^{-\beta_j}Z_j(t)\right)\right\|_\infty
 \le C t^{\nu-\beta_j-2}\log t .
\end{equation}
First taking  $\nu=\beta_j+1/2$ in view of \eqref{prelimU}, we see
that the right-hand side of \eqref{limitODE} is integrable at infinity.
Consequently, there exists $L_j\in\operatorname{Ran}P_j$ such that
\[
 \lim_{t\to\infty}t^{-\beta_j}Z_j(t)=L_j\quad\text{in }X .
\]
By \eqref{UminusZ}, $t^{-\beta_j}e^{(n-2\sigma+j)t}X_j(t)$ has the
same limit. In particular, $e^{(n-2\sigma+j)t}\|X_j(t)\|_\infty=O(t^{\beta_j})$.
We may now take $\nu=\beta_j$ in \eqref{limitODE}. Integrating from
$t$ to infinity gives
\[
 \|t^{-\beta_j}Z_j(t)-L_j\|_\infty
 \le C\int_t^\infty\frac{\log s}{s^2}\dd s
 =C\frac{\log t+1}{t}.
\]
Using \eqref{UminusZ} once more, we conclude that
\begin{equation}\label{fineU}
 e^{(n-2\sigma+j)t}X_j(t)=t^{\beta_j}\left(L_j+O\left(\frac{\log t}{t}\right)\right)
 \quad\text{in }X.
\end{equation}
Since $L_1\in\operatorname{Ran}P_1$, there is a vector $\xi_u\in\R^n$
such that $L_1(\theta)=\xi_u\cdot\theta$. Recalling that
\[
 e^{(n-2\sigma+1)t}X_1(t,\theta)=\frac{u(r\theta)-\bar u(r)}{r},\qquad
 e^{(n-2\sigma)t}X_0(t,\theta)=u(r\theta)-v_\lambda(r\theta),
\]
we obtain \eqref{angular} by taking $j=1$ in \eqref{fineU}. For
$j=0$, $L_0$ is a constant and \eqref{fineU} gives \eqref{matched}.
Finally, if $\lambda'>0$ differs from the value in \eqref{chosenlambda},
then by \eqref{expansion} and \eqref{scaling},
\[
 \lim_{r\to0}r^{n-2\sigma}t^{a+1}
   \big(u(r\theta)-v_{\lambda'}(r\theta)\big)
   =A(b_u-b_v-a\log\lambda')\ne0 .
\]
This contradicts \eqref{matched} with $\lambda'$ in place of
$\lambda$. This completes the proof.\\
\end{proof}

\section{Existence of singular solutions}\label{sec:construction}

We construct a family of positive singular solutions by prescribing
the density of a Riesz potential in an outer annulus. This is possible
because \eqref{model} imposes no boundary or exterior conditions.
We first solve an integral equation in a small punctured ball and
then rescale the solutions to $B_1\setminus\{0\}$. For related
constructions in the second order and fractional cases, see
\cite{CD0,CD}.

We use the operator $J_0$ from \eqref{raw}.
Choose $T>4$ sufficiently large and put
\begin{equation}\label{ansatz}
 w_0(t)=At^{-a}\left(1-q\frac{\log t}{t}\right),
                  \qquad t\ge T/2.
\end{equation}
For a positive continuous function $w$ on $[T,\infty)\times\Sph$, let
\[
 \widetilde w(s,\eta)=
 \begin{cases}
  w_0(s),&T/2\le s<T,\\
  w(s,\eta),&s\ge T .
 \end{cases}
\]
Let $\varphi$ be a continuous function satisfying $0\le\varphi\le2$,
compactly supported in $(T/2,T/2+1)\times\Sph$, and extended by zero
elsewhere. Define
\begin{equation}\label{perturbation}
 \mathcal E_\varphi(t,\theta)=
       \omega\kappa_{2\sigma}\int_{T/2}^T[J_0(t-s)\varphi(s,\cdot)](\theta)\dd s
\end{equation}
and
\begin{equation}\label{map}
 (\mathcal M_\varphi w)(t,\theta)=
 \omega\kappa_{2\sigma}\int_{T/2}^\infty[J_0(t-s)\widetilde w(s,\cdot)^p](\theta)\dd s
       +\mathcal E_\varphi(t,\theta),\qquad t\ge T.
\end{equation}
For $\varphi=0$, we write $\mathcal M_0$ for this operator. The
prescription of $w_0^p+\varphi$ for $s<T$ only concerns the density
outside the ball $B_{e^{-T}}$. The values of the solution there will
be defined by the full Riesz potential.

\begin{lemma}\label{approxerror}
For all sufficiently large $T$ and all $t\ge T$, we have
\begin{equation}\label{defect}
 \left|(\mathcal M_0w_0)(t,\theta)-w_0(t)\right|
       \le Ct^{-a-2}(\log t)^2.
\end{equation}
The constant $C$ is independent of $T$.
\end{lemma}

\begin{proof}
Since $w_0$ is radial, \eqref{HKdef} gives
\begin{align*}
 (\mathcal M_0w_0)(t,\theta)
 &=\omega\kappa_{2\sigma}\int_t^\infty w_0(s)^p\dd s+\omega\kappa_{2\sigma}\int_{T/2}^\infty
 \big([J_0(t-s)1](\theta)-\ind_{\{s>t\}}\big)w_0(s)^p\dd s\\
 &=:I_1(t)+I_2(t).
\end{align*}
By \eqref{ansatz},
\[
 w_0(s)^p=A^ps^{-a-1}
 \left(1-pq\frac{\log s}{s}
      +O\left(\frac{(\log s)^2}{s^2}\right)\right).
\]
Integrating this expression over 
$s$ from $t$ to infinity, we obtain
\begin{equation}\label{Ione}
 I_1(t)=At^{-a}\left(1-q\frac{\log t}{t}
                     -\frac{q}{(a+1)t}
                     +O\left(\frac{(\log t)^2}{t^2}\right)\right).
\end{equation}

For $I_2$, the contribution of $T/2\le s<t/2$ is bounded by
$Ce^{-(n-2\sigma)t/2}\int_{T/2}^\infty s^{-a-1}\dd s\le Ce^{-(n-2\sigma)t/2}$.
For $s\ge t/2$, we have
\begin{align*}
 |w_0(s)^p-A^pt^{-a-1}|
 &\le C s^{-a-2}\log s
     +A^p|s^{-a-1}-t^{-a-1}|\\
 &\le C t^{-a-2}\big(\log t+|s-t|\big).
\end{align*}
It follows from Lemma~\ref{kernel} that
\begin{align*}
 I_2(t)
 &=\omega\kappa_{2\sigma} A^pt^{-a-1}\int_{-\infty}^{t/2}
 \big([J_0(v)1](\theta)-\ind_{\{v<0\}}\big)\dd v
 +O(t^{-a-2}\log t)\\
 &=At^{-a}\left(\frac{aD_{2\sigma}}{t}
                  +O\left(\frac{\log t}{t^2}\right)\right).
\end{align*}
Adding this to \eqref{Ione}, we see that the coefficient of
$At^{-a-1}$ without $\log t$ is
\[
 -\frac{q}{a+1}+aD_{2\sigma}=0.
\]
This cancellation gives \eqref{defect}.\\
\end{proof}

We next solve $w=\mathcal M_\varphi w$ by the contraction mapping principle. Let
$m=a+3/2$ and set
\[
 \mathcal X_m=\left\{g\in C([T,\infty)\times\Sph)\ \bigg|\
 \|g\|_m:=\sup_{t\ge T}t^m\|g(t,\cdot)\|_\infty<\infty\right\}.
\]
Then $\mathcal X_m$ is a Banach space. Consider the complete metric space
\[
 \mathcal B_T=\{w_0+g:g\in\mathcal X_m,\ \|g\|_m\le1\},
 \qquad \operatorname{dist}(w_1,w_2)=\|w_1-w_2\|_m .
\]
The choice $a+1<m<a+2$ will allow us to absorb the error in
\eqref{defect} and to obtain a contraction.

\begin{lemma}\label{existenceintegral}
For all sufficiently large $T$, the map $\mathcal M_\varphi$ has a
unique fixed point $w_\varphi$ in $\mathcal B_T$. Moreover,
$w_\varphi$ is positive, and it is independent of $\theta$ if
$\varphi$ is independent of $\theta$.
\end{lemma}

\begin{proof}
For every $w\in\mathcal B_T$ and every $t\ge T$,
\[
 \left|\frac{w(t,\theta)}{At^{-a}}-1\right|
 \le |q|\frac{\log t}{t}+A^{-1}t^{-3/2}
 \le C\frac{\log T}{T},
\]where the right-hand side is independent of $w$ and $t$. 
Thus every $w$ in this set is positive for large $T$. In particular, one has
$$\widetilde w(s,\eta)^p\le Cs^{-a-1}$$ for all $s\ge T/2$. This bound
and Lemma~\ref{kernel} imply that \eqref{map} is well defined.
To prove continuity, we first integrate over $|t-s|\ge\delta$.
On this set we can use dominated convergence, since
$|\theta-e^{t-s}\eta|^{2\sigma-n}$ is uniformly bounded and
$s^{-a-1}$ is integrable at infinity. The remaining integral is
bounded by $C\int_{-\delta}^\delta\|J_0(v)\|_{X\to X}\dd v$,
which tends to zero as
$\delta\to0$. This also shows that a possible jump of the density at
$s=T$ causes no discontinuity of $\mathcal M_\varphi w$.

Let $w_1,w_2\in\mathcal B_T$. By the mean value theorem, we have
\[
 \omega\kappa_{2\sigma}|w_1(s,\eta)^p-w_2(s,\eta)^p|
 \le\frac{a+1+\varepsilon_T}{s}|w_1(s,\eta)-w_2(s,\eta)|,\quad s\ge T,
\]
where $\varepsilon_T\to0$ as $T\to\infty$. For $s<T$, the two
extensions agree. By \eqref{HKdef} and \eqref{weight} applied to
$J_0(t-s)-\ind_{\{s>t\}}P_0$, we obtain
\begin{align*}
 &\|(\mathcal M_\varphi w_1)(t,\cdot)
                   -(\mathcal M_\varphi w_2)(t,\cdot)\|_\infty\\
 &\quad\le\|w_1-w_2\|_m
 \left((a+1+\varepsilon_T)\int_t^\infty s^{-m-1}\dd s
    +Ct^{-m-1}\right)\\
 &\quad\le\|w_1-w_2\|_m\,t^{-m}
       \left(\frac{a+1+\varepsilon_T}{m}+\frac{C}{t}\right).
\end{align*}
Since $m>a+1$, we can fix $\delta_0\in((a+1)/m,1)$ such that, for
all sufficiently large $T$,
\begin{equation}\label{contract}
 \|\mathcal M_\varphi w_1-\mathcal M_\varphi w_2\|_m
 \le\delta_0\|w_1-w_2\|_m.
\end{equation}
It remains to check that $\mathcal M_\varphi$ maps $\mathcal B_T$ into
itself. For $s$ in the support of $\varphi$ and $t\ge T$, we have
$t-s\ge t-T/2-1$. Thus
\[
 \|\mathcal E_\varphi(t,\cdot)\|_\infty
       \le Ce^{-(n-2\sigma)(t-T/2-1)},\qquad
 \|\mathcal E_\varphi\|_m
       \le CT^m e^{-(n-2\sigma)(T/2-1)}
\]
for $T>m/(n-2\sigma)$ sufficiently large. By Lemma~\ref{approxerror},
\[
 \|\mathcal M_\varphi w_0-w_0\|_m
 \le C\sup_{t\ge T}t^{-1/2}(\log t)^2+CT^m e^{-(n-2\sigma)(T/2-1)}
 \longrightarrow0
\]
uniformly in the admissible $\varphi$. Choosing $T$ so large that the
left hand side is at most $1-\delta_0$, we get from \eqref{contract}
\[
 \|\mathcal M_\varphi w-w_0\|_m
     \le\delta_0\|w-w_0\|_m+1-\delta_0\le1.
\]
The contraction mapping principle now gives the desired fixed point.
When $\varphi$ is radial, the iteration starting from $w_0$ preserves
radial symmetry by the invariance of the Riesz kernel under orthogonal
transformations. Thus the limit is radial as well.\\
\end{proof}

\begin{proof}[Proof of Theorem~\ref{thm:existence}]
We show that the fixed point in Lemma~\ref{existenceintegral} gives a
solution of the original equation. For $0<|y|<e^{-T/2}$, write
$s=\log(1/|y|)$ and $\eta=y/|y|$. Define
\begin{equation}\label{fdensity}
 f_\varphi(y)=
 \begin{cases}
 |y|^{-n}\big(\widetilde w_\varphi(s,\eta)^p+\varphi(s,\eta)\big),
       &0<|y|<e^{-T/2},\\
 0,& |y|\ge e^{-T/2}.
 \end{cases}
\end{equation}
The value at $y=0$ is immaterial. The density belongs to $L^1(\R^n)$
since $\int_T^\infty s^{-a-1}\dd s<\infty$. Put
$u_\varphi=I_{2\sigma} f_\varphi$. Then $u_\varphi$ is positive, continuous
on \(\mathbb{R}^n\setminus\{0\}\), locally integrable and $O(|x|^{2\sigma-n})$ at infinity. In particular
it satisfies the integrability condition in \eqref{tails} for
$\gamma=\sigma$.

Using polar coordinates in the definition of $I_{2\sigma} f_\varphi$ and
the fixed point identity, we see that, for $r=e^{-t}<e^{-T}$,
\[
 r^{n-2\sigma} u_\varphi(r\theta)
   =(\mathcal M_\varphi w_\varphi)(t,\theta)=w_\varphi(t,\theta).
\]
Since $\varphi$ vanishes for $s\ge T$, we have
$f_\varphi=u_\varphi^p$ in $B_{e^{-T}}\setminus\{0\}$. By
\eqref{riesz}, one has 
$$(-\Delta)^\sigma u_\varphi=u_\varphi^p.$$ Moreover,
\begin{equation}\label{wpert}
 r^{n-2\sigma} u_\varphi(r\theta)=At^{-a}\left(1-q\frac{\log t}{t}\right)
                    +O(t^{-a-3/2}).
\end{equation}
Hence the singularity is nonremovable and \eqref{buniqueness} gives
$b_{u_\varphi}=0$ on this small ball.

For $\varphi=0$, denote the fixed point and the corresponding
solution by $w_*$ and $u_*$, respectively. Both are radial by
Lemma~\ref{existenceintegral} and the rotation invariance of the
Riesz potential.

To construct a nonradial solution, choose a nonzero function
$\chi\in C_c^\infty((T/2,T/2+1))$ with $0\le\chi\le1$.
Let $e_1=(1,0,\ldots,0)$ and take
$\varphi(s,\eta)=\chi(s)(1+e_1\cdot\eta)$. Let
$\mathcal R\theta=\theta-2(e_1\cdot\theta)e_1$ and
$\Sigma=\{\theta\in\Sph:e_1\cdot\theta>0\}$. For
$\theta,\eta\in\Sigma$ and $v\ne0$, we have
\[
 |\mathcal R\theta-e^v\eta|^2-|\theta-e^v\eta|^2
 =4e^v(e_1\cdot\theta)(e_1\cdot\eta)>0 .
\]
By reflection, for any $z\in X$ we have
\begin{align*}
 &[J_0(v)z](\theta)-[J_0(v)z](\mathcal R\theta)\\
 &\quad=\int_\Sigma
 \left(\frac{1}{|\theta-e^v\eta|^{n-2\sigma}}
 -\frac{1}{|\mathcal R\theta-e^v\eta|^{n-2\sigma}}\right)
   \big(z(\eta)-z(\mathcal R\eta)\big)\dd\mu(\eta).
\end{align*}
The first factor in the integrand is positive for
$\theta,\eta\in\Sigma$. Since $\varphi(s,\eta)\ge
\varphi(s,\mathcal R\eta)$ on $\Sigma$ and $w_0$ is radial, the
above identity shows inductively that every iterate $w$ satisfies
\[
 w(t,\theta)\ge w(t,\mathcal R\theta),\qquad\theta\in\Sigma .
\]
The same inequality holds for $w_\varphi$. Applying the identity
again in the fixed point equation with $\theta=e_1$, we obtain
\[
 w_\varphi(t,e_1)-w_\varphi(t,-e_1)
 \ge\mathcal E_\varphi(t,e_1)-\mathcal E_\varphi(t,-e_1).
\]
By \eqref{farfieldK}, we have
\[
 \lim_{t\to\infty}e^{(n-2\sigma+1)t}
 \big(\mathcal E_\varphi(t,e_1)-\mathcal E_\varphi(t,-e_1)\big)
 =\frac{2(n-2\sigma)\omega\kappa_{2\sigma}}{n}\int_{T/2}^{T/2+1}e^{(n-2\sigma+1)s}\chi(s)\dd s>0 .
\]
It follows that, for some $c>0$ and all sufficiently small
$r=e^{-t}$,
\[
 u_\varphi(re_1)-u_\varphi(-re_1)
 =r^{2\sigma-n}\big(w_\varphi(t,e_1)-w_\varphi(t,-e_1)\big)
 \ge cr .
\]
Set $\delta=e^{-T}$ and define
\[
 U(x)=\delta^{n-2\sigma}u_*(\delta x),\qquad
 u(x)=\delta^{n-2\sigma}u_\varphi(\delta x).
\]
Both functions solve \eqref{model} in
$B_1\setminus\{0\}$. The solution $U$ is radial. For the second solution, we have
\[
 u(re_1)-u(-re_1)\ge c\delta^{n-2\sigma+1}r>0
\]
for all sufficiently small $r$. Thus $u$ is nonradial.
By \eqref{wpert}, both solutions have a nonremovable singularity at
the origin.

We now use the notation $X_j$, $Z_j$, $L_j$ and $\beta_j$ from the
proof of Theorem~\ref{fine}. We claim that if \(L_j=0\) for $j=0,1$, then
\begin{equation}
\label{zerolimit}\lim_{t\to\infty}e^{(n-2\sigma+j)t}\|X_j(t)\|_\infty=0 .
\end{equation}
Indeed, if $e^{(n-2\sigma+j)t}\|X_j(t)\|_\infty=O(t^\nu)$ for some
$\nu\le\beta_j$ and $L_j=0$, integration of \eqref{limitODE} gives
\[
 \|Z_j(t)\|_\infty\le
 Ct^{\beta_j}\int_t^\infty s^{\nu-\beta_j-2}\log s\dd s
 \le Ct^{\nu-1}\log t .
\]
Hence, by \eqref{UminusZ},
$e^{(n-2\sigma+j)t}\|X_j(t)\|_\infty=O(t^{\nu-1/2})$.
Starting with $\nu=\beta_j$ and repeating the argument finitely
many times, we obtain \eqref{zerolimit}.

For the nonradial solution $u$ constructed above, the lower bound
at the two antipodal points gives, with $r=e^{-t}$,
\[
 e^{(n-2\sigma+1)t}\big(X_1(t,e_1)-X_1(t,-e_1)\big)
 =\frac{u(re_1)-u(-re_1)}{r}\ge c\delta^{n-2\sigma+1}>0
\]
for all large $t$. If $\xi_u=0$, then $L_1=0$, contradicting
\eqref{zerolimit}. Hence $\xi_u\ne0$.

To construct the second radial solution, take
$\varphi(s,\eta)=\chi(s)$ with the same $\chi$ and $T$ as above.
Write $w_\chi$ and $u_\chi$ for the resulting fixed point and
solution. Then $V(x)=\delta^{n-2\sigma}u_\chi(\delta x)$ is a
positive radial solution of \eqref{model} with a nonremovable
singularity at the origin. By \eqref{scaling} and \eqref{wpert}, one has
$$b_V=b_U=a\log\delta.$$ Hence \eqref{chosenlambda} gives $\lambda=1$
for the pair $(V,U)$.
Since the Riesz kernel is positive and $z\mapsto z^p$ is increasing for $z>0$,
the iterates of \eqref{map} starting from $w_0$ with perturbation
$\chi$ dominate those with zero perturbation. Passing to the limit
and subtracting the fixed point equations gives
\[
 w_\chi(s)-w_*(s)\ge\mathcal E_\chi(s).
\]
By \eqref{farfieldK} and the compact support of $\chi$,
\[
 C_\chi:=\lim_{s\to\infty}e^{(n-2\sigma)s}\mathcal E_\chi(s)
 =\omega\kappa_{2\sigma}\int_{T/2}^{T/2+1}
 e^{(n-2\sigma)\tau}\chi(\tau)\dd\tau>0.
\]
Taking $s=t+T$, we obtain
\[
 e^{(n-2\sigma)t}X_0(t)=V(r)-U(r)
 =r^{2\sigma-n}\big(w_\chi(t+T)-w_*(t+T)\big)
 \ge r^{2\sigma-n}\mathcal E_\chi(t+T).
\]
Hence $\liminf_{t\to\infty}e^{(n-2\sigma)t}X_0(t)\ge\delta^{n-2\sigma}C_\chi>0$.
By \eqref{zerolimit}, $L_0\ne0$, so $L(V,U)\ne0$ in
\eqref{matched}. Finally, Theorem~\ref{main}(ii) gives
\eqref{expansion} for all three solutions. This completes the proof.
\end{proof}

\section{Acknowledgement}
The research of Y.~L\"{u} was partially supported by NSFC grants
12401263 and 12571225 and by the Shanghai Frontiers Science Center
of Modern Analysis.
The research of M. Xu is supported by the China Postdoctoral Science Foundation (No. 2026M800552). The authors used AI-assisted tools, principally ChatGPT/Codex, for brainstorming and manuscript editing. AI output was not treated as a
mathematical authority. The authors independently verified all theorem statements, proofs, calculations, constants, citations, and final prose, and take full responsibility
for the contents of the paper.

\end{document}